\documentclass[11pt,a4paper]{amsart}
\usepackage[T1]{fontenc}
\usepackage{lmodern}
\usepackage[margin=26mm]{geometry}
\usepackage{amsmath,amssymb,mathtools,mathrsfs,booktabs,array,longtable}
\usepackage[expansion=false]{microtype}
\usepackage{etoolbox}

\makeatletter
\patchcmd{\@settitle}{\uppercasenonmath\@title}{\Large}{}
  {\PackageWarningNoLine{macdonald}{Could not format the title}}
\patchcmd{\@setauthors}{\MakeUppercase{\authors}}{\normalsize\authors}{}
  {\PackageWarningNoLine{macdonald}{Could not format the authors}}
\patchcmd{\maketitle}{\uppercasenonmath\shorttitle}{}{}
  {\PackageWarningNoLine{macdonald}{Could not preserve running title case}}
\patchcmd{\maketitle}{\@nx\MakeUppercase{\the\toks@}}{\the\toks@}{}
  {\PackageWarningNoLine{macdonald}{Could not preserve running author case}}
\patchcmd{\maketitle}{\thispagestyle{firstpage}}{\thispagestyle{plain}}{}
  {\PackageWarningNoLine{macdonald}{Could not change the first-page style}}
\makeatother

\usepackage[
  pagebackref,
  colorlinks=true,
  linkcolor=blue,
  citecolor=blue,
  urlcolor=blue
]{hyperref}

\hypersetup{
  pdftitle={Alternating pair product formulas for staircase Macdonald polynomials},
  pdfauthor={Ziyang Jiang and Naihuan Jing}
}

\newtheorem{theorem}{Theorem}[section]
\newtheorem{proposition}[theorem]{Proposition}
\newtheorem{lemma}[theorem]{Lemma}
\newtheorem{corollary}[theorem]{Corollary}
\theoremstyle{definition}

\theoremstyle{remark}

\newcommand{\Alt}{\operatorname{Alt}}
\newcommand{\Sym}{\operatorname{Sym}}
\newcommand{\G}{\mathcal G}
\newcommand{\QQ}{\mathbb Q}
\newcommand{\ZZ}{\mathbb Z}
\newcommand{\CC}{\mathbb C}
\newcommand{\Res}{\operatorname{Res}}

\newcommand{\sgn}{\operatorname{sgn}}
\newcommand{\Disc}{\mathcal D}
\DeclareMathOperator{\Frac}{Frac}

\numberwithin{equation}{section}
\AtBeginDocument{\pagestyle{plain}}

\title[Alternating pair product formulas for staircase Macdonald polynomials]
  {Alternating pair product formulas\\
   for staircase Macdonald polynomials}
\author{Ziyang Jiang}
\address{Department of Mathematics, North Carolina State University, Raleigh, NC 27695, USA}
\email{zjiang29@ncsu.edu}
\author{Naihuan Jing}
\address{Department of Mathematics, North Carolina State University, Raleigh, NC 27695, USA}
\email{jing@ncsu.edu}
\date{}
\subjclass[2020]{Primary 05E05; Secondary 33D52}
\keywords{Macdonald polynomials, staircase partitions,
  alternating pair product formulas, parameter specializations,
  $q$-discriminants, wheel conditions}
\begin{document}
\begin{abstract}
Let $m\ge1$ and let $C\subset(\CC^\times)^2$ be an irreducible closed
curve on which $q$ has infinite multiplicative order. Let $F$ be an
algebraic extension of $\CC(C)$ and set $\delta_N=(N-1,\ldots,0)$.
We classify the curves $C=C(q, t)$ for which there is a homogeneous kernel
$K\in F[x,y]_{m+1}$ with $[x^{m+1}]K=1$ such that, for every $N\ge1$,
the Macdonald polynomial $P_{m\delta_N}(q, t)$ is regular at the generic
point of $C$ and
\[
 \frac{\Alt_N\prod_{1\le i<j\le N}K(x_i,x_j)}
      {\prod_{i<j}(x_i-x_j)}
 =c_N P_{m\delta_N}|_C,\qquad c_N\in F^\times,
\]
where $\Alt_N$ is the antisymmetrizer in $S_N$.
For $m=1$, the curves are $t=q$, $t=1$, $t=-1$, and $qt^3=1$.
For $m\ge2$, the first two curves occur together with
$t^2q^{m-1}=1$ for even $m$ or $tq^{(m-1)/2}=-1$ for odd $m$.
We determine all such kernels and show that $c_N=C_N(d)=\prod_{j=1}^N\sum_{r=0}^{j-1}(-d)^r$, where
$d=[y^{m+1}]K$.
Each listed curve admits a parameter $u$ for which
$P_{m\delta_N}|_C\in\ZZ[u+u^{-1}][X]^{S_N}$.
Allowing arbitrary nonzero homogeneous kernels of degree $m+1$,
we also show that the possible target sequences are shifted staircases
with parts $\lambda_i^{(N)}=(m-2a)(N-i)+a(N-1)$, where $a$ is the largest
integer such that $(xy)^a$ divides $K$.
\end{abstract}
\maketitle
\setcounter{tocdepth}{1}
{\footnotesize\tableofcontents}

\section{Introduction}\label{sec:introduction}

\subsection*{Motivation}

Let $\delta_N=(N-1,N-2,\ldots,0)$. Two classical specializations of
the monic Macdonald polynomial $P_{m\delta_N}(X; q, t)$ admit a common
description. On $t=q$, the Schur alternant gives
\[
 P_{m\delta_N}(X;q,q)=s_{m\delta_N}(X)
 =\frac{\det\bigl(x_i^{(m+1)(N-j)}\bigr)_{i,j=1}^N}
        {\det\bigl(x_i^{N-j}\bigr)_{i,j=1}^N}
 =\prod_{i<j}\frac{x_i^{m+1}-x_j^{m+1}}{x_i-x_j}.
\]
On $t=1$, one has $P_{m\delta_N}(X;q,1)=m_{m\delta_N}(X)$
\cite[Chapters~I and~VI]{Mac}. To obtain either polynomial from
a single polynomial $K(x,y)$, define the alternating pair product
\[
 \G_N(K)=
 \frac{\displaystyle\sum_{\sigma\in S_N}\sgn(\sigma)
       \prod_{1\le i<j\le N}K(x_{\sigma(i)},x_{\sigma(j)})}
      {\displaystyle\prod_{1\le i<j\le N}(x_i-x_j)}.
\]
We call an identity $\G_N(K)=c_NP_\lambda|_C$, with $c_N\ne0$,
an alternating pair product formula.
The kernels $K(x,y)=x^{m+1}$ and $K(x,y)=x^m(x-y)$ give the
Schur polynomial $s_{m\delta_N}(X)$ and the monomial symmetric
polynomial $m_{m\delta_N}(X)$, respectively.
In both examples the kernel is independent of $N$. We ask along which curves in the $(q,t)$-plane such formulas hold, which kernels give them, and which sequences of partitions
$(\lambda^{(N)})_{N\ge1}$ can occur. 

\subsection*{Related work}

Our problem combines alternant formulas and product
factorizations for Schur and Macdonald polynomials. In type~$A$, Colmenarejo and Ram \cite[Theorem~2.3]{CR}
give Macdonald's formula \cite[(5.8.12)]{Mac03} as $ P_\lambda(X;q,t)
 =\frac{\Alt_N E_{\lambda+\delta_N}(X;q,t/q)}{\Delta_N(X)}$, where $E_\mu(X;q,t)$ is the monic nonsymmetric Macdonald polynomial
indexed by the weak composition $\mu$. The classification of Schur polynomials that factor into bivariate
polynomials follows from the irreducibility theorem in
\cite[Theorem~3.1]{DZ}.

For staircase Macdonald polynomials at special parameters, wheel
conditions give vanishing relations that lead to product formulas.
See \cite{FJMM,FJMMT} for the wheel conditions and \cite{BL,CDL}
for the staircase factorizations. King, Toumazet, and Wybourne
\cite[Section~3]{KTW} study the Schur expansion of the $q$-discriminant
and the symmetry of its coefficients. See \cite{BF,NS} for shift identities and related parameter changes.
In the nonsymmetric setting, regularity, divisibility, and product
formulas are studied in \cite{BF,Gatica,CD20,CDL22}.

On the exceptional curve $qt^3=1$, ordinary and doubled staircase
specializations are connected with Pfaffian formulas and six-vertex
partition functions. For the Pfaffian formulas and the Jack limit,
see \cite{Idz,FZJ,BMRW}. For the six-vertex connections and
recursions, see \cite{FB,Kup,RS}.

Our proof of necessity uses two functional
equations. The first comes from the Macdonald eigenvalue equation
and is related to a functional equation for Hirzebruch genera
\cite[\S4]{Mus}. The second comes from recovering the kernel from a
prescribed symmetric pair product. For the corresponding form of
Sutherland's equation, see \cite{Suth,Quesne}.
\subsection*{Organization of the paper}

Section~\ref{sec:introduction} closes with the notation and main results.
Section~\ref{sec:preliminaries} gives a criterion for regular
specialization of Macdonald polynomials and establishes rank
reduction and coefficient formulas for the alternating quotient.
Sections~\ref{sec:pair-products} and~\ref{sec:product-kernels}
classify pair-product factorizations of staircase Macdonald
polynomials and determine the kernels on the candidate curves.
Section~\ref{sec:9} completes the curve
classification using identities in low ranks.
Section~\ref{sec:integrality} proves regularity and integrality on
the classified curves. It establishes the alternant formula in
every rank for $m=1$ on the exceptional curve $qt^3=1$ and reduces
arbitrary target partitions to staircases by removing rectangular
shifts. Appendix~\ref{app:proofs} gives the coefficient identities and the proofs of
the two propositions in Section~\ref{sec:9}.
Exact computer algebra is used to check the branching and Schur
coefficients and the polynomial eliminations in the necessity proof.
Appendix~\ref{app:exact-verification} describes the five verification
scripts. The Data Availability Statement gives the repository link.

\subsection*{Notation and main results}
For $X=(x_1,\ldots,x_N)$, put $\delta_N=(N-1,\ldots,0)$ and
$\Delta_N(X)=\prod_{i<j}(x_i-x_j)$. We classify the alternating pair product formulas
\begin{equation}\label{eq:intro-problem}
 \G_N(K)=c_NP_{m\delta_N}(X;q,t),\qquad
 \G_N(K)=\frac{\Alt_N\prod_{i<j}K(x_i,x_j)}{\Delta_N(X)},
 \qquad c_N\ne0,
\end{equation}
where $m\ge1$, $P_\lambda$ is monic, and the same homogeneous
$K\in F[x,y]_{m+1}$ is used for every $N$. Our conventions are
\[
 \Alt_Nf=\sum_{\sigma\in S_N}\sgn(\sigma)\sigma f,
 \qquad \Sym_Nf=\sum_{\sigma\in S_N}\sigma f,
 \qquad
 \G_N(K)=\Sym_N\prod_{i<j}\frac{K(x_i,x_j)}{x_i-x_j}.
\]
The last identity follows from $\sigma\Delta_N=\sgn(\sigma)\Delta_N$.

\subsubsection*{Curves, restrictions and normalization}
Let $C\subset(\CC^\times)^2$ be an irreducible Zariski-closed curve. Set
\[
 \begin{gathered}
 A=\CC[q^{\pm1},t^{\pm1}],\qquad
 \mathfrak p_C=\{f\in A:f(a,b)=0\text{ for all }(a,b)\in C\},\\
 \mathcal O_C=A_{\mathfrak p_C}
 =\{\frac{a}{b}:a,b\in A,\ b\notin\mathfrak p_C\},\qquad
 \CC(C)=\Frac(A/\mathfrak p_C).
 \end{gathered}
\]
For $u=a/b\in\mathcal O_C$, write $u|_C=\bar a/\bar b\in\CC(C)$.
We use the same letters $q,t$ for their images in $\CC(C)$ and assume
\begin{equation}\label{eq:generic-hypotheses}
 F/\CC(C)\text{ is an algebraic extension},\qquad
 q^a\ne1\quad(a\in\ZZ_{>0}).
\end{equation}
Canonical regularity means coefficientwise regularity of the monic
polynomial before restriction:
\[
 P_\lambda\text{ is canonically regular along }C
 \quad\Longleftrightarrow\quad
 P_\lambda\in\mathcal O_C[X]^{S_N}.
\]
For $N=2$, \eqref{eq:intro-problem} reads $[x^{m+1}]K-[y^{m+1}]K=[x^m]\G_2(K)=c_2\ne0$. Thus one endpoint coefficient is nonzero. Scaling $K$ and, if needed,
reversing its variables gives $[x^{m+1}]K=1$; reversal multiplies
$\G_N(K)$ by $(-1)^{\binom N2}$. Put
\begin{equation}\label{eq:leading-scalar-intro}
 d=[y^{m+1}]K,\qquad
 C_N(d)=\prod_{j=1}^N\sum_{h=0}^{j-1}(-d)^h.
\end{equation}
Lemma~\ref{lem:leading} gives
$[X^{m\delta_N}]\G_N(K)=C_N(d)$; hence every scalar in
\eqref{eq:intro-problem} equals $C_N(d)$.

Define
\begin{equation}\label{eq:discriminant-locus}
 \Disc_m=\{(q,t)\in(\CC^\times)^2:t^2q^{m-1}=1,
                     \ (-t)^mq^{m(m-1)/2}=1\}.
\end{equation}
In particular,
\[
 \Disc_1=\{t=-1\},\qquad
 \begin{cases}
 \Disc_{2k}=\{t^2q^{2k-1}=1\},&k\ge1,\\
 \Disc_{2s+1}=\{tq^s=-1\},&s\ge1.
 \end{cases}
\]
All curve equations below are understood inside $(\CC^\times)^2$.

\begin{theorem}[Curve classification]\label{thm:main}
Let $m\ge1$ and assume \eqref{eq:generic-hypotheses}. Then
\begin{enumerate}
\item[$\mathrm{(i)}$] $m=1$:
\[
 \begin{gathered}
 \left.\begin{gathered}
 \exists K\in F[x,y]_2,\quad [x^2]K=1,\\
 \forall N\ge1:\;
 P_{\delta_N}\in\mathcal O_C[X]^{S_N},\quad
 \G_N(K)\in F^\times(P_{\delta_N}|_C)
 \end{gathered}
 \right\}\\[2pt]
 \Longleftrightarrow\quad
 C\in\bigl\{\{t=q\},\{t=1\},\{t=-1\},\{qt^3=1\}\bigr\}.
 \end{gathered}
\]
\item[$\mathrm{(ii)}$] $m\ge2$:
\[
 \begin{gathered}
 \left.\begin{gathered}
 \exists K\in F[x,y]_{m+1},\quad [x^{m+1}]K=1,\\
 \forall N\ge1:\;
 P_{m\delta_N}\in\mathcal O_C[X]^{S_N},\quad
 \G_N(K)\in F^\times(P_{m\delta_N}|_C)
 \end{gathered}
 \right\}\\[2pt]
 \Longleftrightarrow\quad
 C\in\bigl\{\{t=q\},\{t=1\},\Disc_m\bigr\}.
 \end{gathered}
\]
\end{enumerate}
For every such kernel, $d=[y^{m+1}]K$ satisfies
\[
 \G_N(K)=C_N(d)P_{m\delta_N}|_C,\qquad C_N(d)\ne0\quad(N\ge1).
\]
\end{theorem}

On the two pair-product curves, define
\[
 p(x,y)=
 \begin{cases}
 \dfrac{x^{m+1}-y^{m+1}}{x-y}, & C=\{t=q\},\\[6pt]
 \displaystyle\prod_{h=0}^{m-1}(x-tq^h y), & C=\Disc_m.
 \end{cases}
\]
The normalized kernels are
\begin{equation}\label{eq:intro-fiber}
 K_{e,\beta}(x,y)
 =\frac{(x-y)p(x,y)}{x^e-y^e}(x^e-\beta y^e),
 \qquad e\ge1,\quad x^e-y^e\mid(x-y)p(x,y).
\end{equation}
At $\beta=1$, every label gives $(x-y)p$.  The complete lists for
$m=1$ and $m\ge2$ are
\begin{equation}\label{eq:intro-fiber-list}
\begin{array}{c|c|l}
 m&C&K(x,y)\\ \hline
 1&\{t=q\},\ \{t=-1\}&x^2-\beta y^2,\quad(x+y)(x-\beta y)\\[2pt]
 1&\{t=1\}&x(x-y)\\[2pt]
 1&\{qt^3=1\}&(x-ty)(x-t^{-2}y),\quad(x-t^{-1}y)(x-t^2y)\\ \hline
 \ge2&\{t=q\}&K_{e,\beta},\quad e\mid m+1\\[2pt]
 \ge2&\{t=1\}&x^m(x-y)\\[2pt]
 \ge2&\Disc_m&K_{e,\beta},\quad e\mid\gcd(2,m+1).
\end{array}
\end{equation}
Here $\beta\in F$ satisfies $\beta=1\quad\text{or}\quad\beta^a\ne1\ (a\ge1)$. Write $[N]^+_\beta!=\prod_{j=1}^N\sum_{h=0}^{j-1}\beta^h$, so that
$C_N(-\beta)=[N]^+_\beta!$.

\begin{theorem}\label{cor:detection}
Let $m\ge1$, assume \eqref{eq:generic-hypotheses}, and let
$K\in F[x,y]_{m+1}$ satisfy $[x^{m+1}]K=1$. Put $d=[y^{m+1}]K$
and assume $C_N(d)\ne0$ for every $N\ge1$. Then
\[
 \left.
 \begin{gathered}
 P_{m\delta_N}\in\mathcal O_C[X]^{S_N},\\
 \G_N(K)=C_N(d)P_{m\delta_N}|_C
 \end{gathered}
 \right\}\ (N=2,3,4,5)
 \quad\Longleftrightarrow\quad
 (C,K)\text{ occurs in \eqref{eq:intro-fiber-list}}.
\]
Every pair listed in \eqref{eq:intro-fiber-list} satisfies these identities for all $N\ge1$.
\end{theorem}

\medskip
\noindent\textit{$N=5$ is necessary for Theorem~\ref{cor:detection}:}
Take $m=1$, $C=\{t=1\}$, and
\[
 d=\frac{1+2\sqrt{-2}}{3},\qquad
 K(x,y)=x^2+\frac{1+d}{2}xy+dy^2.
\]
The trace of $d$ over $\QQ$ is $2/3$, so $-d$ is not a root of
unity and $C_N(d)\ne0$ for all $N$. Direct expansion gives
$\G_N(K)=C_N(d)m_{\delta_N}$ for $N=2,3,4$. At $N=5$,
\[
 [s_{(3,3,2,1,1)}]
 \left(\frac{\G_5(K)}{C_5(d)}-m_{\delta_5}\right)
 =-\frac{36}{11}.
\]

\begin{theorem}[Canonical regularity and integrality]\label{thm:integral-intro}
Let $m,N\ge1$, assume \eqref{eq:generic-hypotheses}, and let $C$
be one of the curves listed for this $m$ in Theorem~\ref{thm:main}.
Then $P_{m\delta_N}\in\mathcal O_C[X]^{S_N}$, with the following specializations.
\begin{enumerate}
\item[$\mathrm{(i)}$] $m=1$:
\[
\begin{aligned}
 P_{\delta_N}(X;q,q)
 &=P_{\delta_N}(X;q,-1)
 =s_{\delta_N}(X)=\prod_{i<j}(x_i+x_j)\in\ZZ[X]^{S_N},\\
 P_{\delta_N}(X;q,1)&=m_{\delta_N}(X)\in\ZZ[X]^{S_N},\\
 P_{\delta_N}(X;u^{-3},u)&\in\ZZ[u+u^{-1}][X]^{S_N}.
\end{aligned}
\]
\item[$\mathrm{(ii)}$] $m\ge2$:
\[
\begin{aligned}
 P_{m\delta_N}(X;q,q)&=s_{m\delta_N}(X)\in\ZZ[X]^{S_N},\\
 P_{m\delta_N}(X;q,1)&=m_{m\delta_N}(X)\in\ZZ[X]^{S_N},\\
 P_{2k\delta_N}(X;u^2,u^{1-2k})&\in\ZZ[u+u^{-1}][X]^{S_N}
                                      &&(k\ge1),\\
 P_{(2s+1)\delta_N}(X;q,-q^{-s})&\in\ZZ[q+q^{-1}][X]^{S_N}
                                      &&(s\ge1).
\end{aligned}
\]
\end{enumerate}
The monomial and Schur coefficients belong to the same indicated rings.
\end{theorem}

\begin{corollary}[Arbitrary target partitions]\label{cor:arbitrary-targets}
Assume \eqref{eq:generic-hypotheses}. Let $m\ge1$ and
$0\ne K\in F[x,y]_{m+1}$. For each $N\ge1$, let $\lambda^{(N)}$
be a partition with at most $N$ parts. Put
\[
 a=\max\{j\ge0:(xy)^j\mid K\},\qquad h=m-2a,
\]
and write $(b^N)=(b,\ldots,b)$ for the partition with $N$ parts equal
to $b$.

\begin{enumerate}
\item[\textup{(a)}] \textup{Partitions and kernels.}
The conditions
\[
 P_{\lambda^{(N)}}\in\mathcal O_C[X]^{S_N},\qquad
 \G_N(K)\in F^\times\bigl(P_{\lambda^{(N)}}|_C\bigr)
 \qquad(N\ge1)
\]
hold if and only if
\[
 0\le a\le\lfloor m/2\rfloor,\qquad
 \lambda^{(N)}=h\delta_N+\bigl((a(N-1))^N\bigr)
 \qquad(N\ge1),
\]
and, up to nonzero scaling and exchange of $x,y$,
\[
 \begin{cases}
 \displaystyle
 \left(C,\frac{K}{(xy)^a}\right)
 \text{ is listed in \eqref{eq:intro-fiber-list} with }m=h,
 & h\ge1,\\[6pt]
 \displaystyle
 \frac{K}{(xy)^a}=x-\beta y,\quad
 \beta\in F,\quad
 \beta=1\ \text{or}\ \beta^j\ne1\text{ for all }j\ge1,
 & h=0.
 \end{cases}
\]

\item[\textup{(b)}] \textup{Curves.}
For fixed $m\ge1$, we say that a curve $C$ occurs if the conditions in \textup{(a)}
hold for some kernel $K$ and some sequence of partitions
$(\lambda^{(N)})_{N\ge1}$. If $m$ is even, every curve satisfying
\eqref{eq:generic-hypotheses} occurs. If $m=2s+1$, exactly $s+4$
curves occur:
\[
 t=q,\qquad t=1,\qquad qt^3=1,\qquad
 tq^j=-1\quad(0\le j\le s).
\]

\item[\textup{(c)}] \textup{Specializations and integrality.}
Suppose that $C$, $K$, and $(\lambda^{(N)})_{N\ge1}$ satisfy the
equivalent conditions in \textup{(a)}, and let $a$ and $h$ be as above.
For every $N\ge1$,
\[
 P_{\lambda^{(N)}}|_C
 =(x_1\cdots x_N)^{a(N-1)}
 \begin{cases}
 P_{h\delta_N}|_C, & h\ge1,\\
 1,                & h=0.
 \end{cases}
\]
If $h\ge1$, then for every partition $\mu$ with
$|\mu|=|\lambda^{(N)}|$ and $\ell(\mu)\le N$,
\[
 [m_\mu]\bigl(P_{\lambda^{(N)}}|_C\bigr),\quad
 [s_\mu]\bigl(P_{\lambda^{(N)}}|_C\bigr)
 \in
 \begin{cases}
 \ZZ, & t=q,\quad t=1,\quad\text{or}\quad (h,t)=(1,-1),\\
 \ZZ[u+u^{-1}], & h=2k,\quad k\ge1,\quad (q,t)=(u^2,u^{1-2k}),\\
 \ZZ[q+q^{-1}], & h=2r+1,\quad r\ge1,\quad t=-q^{-r},\\
 \ZZ[u+u^{-1}], & h=1,\quad (q,t)=(u^{-3},u).
 \end{cases}
\]
\end{enumerate}
\end{corollary}

\section{Preliminaries and normalization}\label{sec:preliminaries}
For partitions of length at most $N$, we write $\mu\le\lambda$ or
$\mu\unlhd\lambda$ for dominance and $\mu<\lambda$ or $\mu\lhd\lambda$
for strict dominance. Write $m_\lambda$ and $s_\lambda$ for the monomial
and Schur symmetric polynomials. Over $\QQ(q,t)$,
\[
 P_\lambda=m_\lambda+\sum_{\mu<\lambda}u_{\lambda\mu}(q,t)m_\mu,
 \qquad M_1^{(N)}P_\lambda=E_\lambda^{(N)}P_\lambda,
\]
where
\[
 M_1^{(N)}(q,t)=\sum_{i=1}^N
 \prod_{j\ne i}\frac{tx_i-x_j}{x_i-x_j}\,T_{q,x_i},
 \qquad E_\lambda^{(N)}=\sum_{i=1}^Nq^{\lambda_i}t^{N-i}.
\]
Here $T_{q,x_i}f(X)=f(x_1,\ldots,qx_i,\ldots,x_N)$. By \cite[Chapter~VI, (3.9)--(3.10) and (4.15)]{Mac},
\[
 M_1^{(N)}m_\lambda
 = E_\lambda^{(N)}m_\lambda
   + \sum_{\mu<\lambda} a_{\lambda\mu}(q,t)m_\mu,
 \qquad a_{\lambda\mu}(q,t)\in\ZZ[q,t].
\]

\begin{lemma}\label{lem:spectral-regularity}
For an irreducible curve $C\subset(\CC^\times)^2$, suppose
$(E_\lambda^{(N)}-E_\mu^{(N)})|_C\ne0$ for all $\mu<\lambda$.
Then $P_\lambda\in \mathcal O_C[X]^{S_N}$. The system
\[
 M_1^{(N)}|_C\,f=E_\lambda^{(N)}|_C\,f,\qquad
 f\in m_\lambda+\sum_{\mu<\lambda}\CC(C)m_\mu
\]
has the unique solution $f=P_\lambda|_C$.
\end{lemma}
\begin{proof}
The triangular recursion in
\cite[Chapter~VI, \S4, proof of~(4.7), equation~(1)]{Mac},
applied to $M_1^{(N)}$, reads
\[
 u_{\lambda\lambda}=1,\qquad
 u_{\lambda\mu}
 =\frac{\sum_{\mu<\nu\le\lambda}a_{\nu\mu}u_{\lambda\nu}}
        {E_\lambda^{(N)}-E_\mu^{(N)}}.
\]
All denominators are units in $\mathcal O_C$, so descending induction gives
regularity. The restricted recursion uniquely determines the monic eigenvector.
\end{proof}

The following lemma extends the simplicity argument of
\cite[Lemma~3.1]{BL}.

\begin{lemma}\label{lem:staircase-spectrum}
Let $v$ be indeterminate, $a\in\ZZ_{>0}$, $b\in\ZZ$,
$\epsilon\in\CC^\times$, and $h\in\ZZ_{\ge0}$, with $ah+2b>0$.
At $(q,t)=(v^a,\epsilon v^b)$, every partition $\mu$ of length
at most $N$ satisfies
\[
 E_\mu^{(N)}=E_{h\delta_N}^{(N)}\quad\Longrightarrow\quad\mu=h\delta_N.
\]
Consequently, $P_{h\delta_N}$ is canonically regular along the image
curve $C$. On the space of homogeneous symmetric polynomials in $X$
of degree $h\binom N2$ over $\CC(C)$, the eigenspace of $M_1^{(N)}|_C$
with eigenvalue $E_{h\delta_N}^{(N)}|_C$ is one-dimensional, with basis
$P_{h\delta_N}|_C$.
\end{lemma}
\begin{proof}
Expanding $E_\mu^{(N)}=E_{h\delta_N}^{(N)}$ at $q=v^a$ and
$t=\epsilon v^b$ gives
$\sum_{j=0}^{N-1}\epsilon^j v^{a\mu_{N-j}+bj}
 =\sum_{j=0}^{N-1}\epsilon^j v^{(ah+b)j}$.
Since $ah+b=\frac{1}{2}(2ah+2b)=\frac{1}{2}[ah+(ah+2b)]>0$, the $N$ distinct exponents on the right force
$a\mu_{N-j}+bj=(ah+b)\sigma(j)$ for a permutation $\sigma$.
If $\sigma(j+1)<\sigma(j)$, then
$0\le a(\mu_{N-j-1}-\mu_{N-j})
=(ah+b)(\sigma(j+1)-\sigma(j))-b
\le -(ah+b)-b=-(ah+2b)<0$, a contradiction.
Thus $\sigma$ is the identity and $\mu=h\delta_N$.
The remaining claims follow from Lemma~\ref{lem:spectral-regularity}
and triangularity.
\end{proof}

The alternating numerator in \eqref{eq:intro-problem} is divisible by
$\Delta_N$, so $\G_N(K)$ is a symmetric polynomial. We use the monic
normalization and endpoint parameter $d$ from Section~\ref{sec:introduction}.

\begin{lemma}\label{lem:leading}
Let $m\ge0$, $K\in F[x,y]_{m+1}$, $[x^{m+1}]K=1$ and
$d=[y^{m+1}]K$.
For $N\ge2$ and $Y=(y_1,\ldots,y_{N-1})$,
\begin{equation}\label{eq:kernel-endpoints}
\begin{aligned}
 [z^{m(N-1)}]\G_N(K)(z,Y)
 &=\left(\sum_{j=0}^{N-1}(-d)^j\right)\G_{N-1}(K)(Y),\\
 \G_N(K)(0,Y)
 &=\left(\sum_{j=0}^{N-1}(-d)^j\right)
   (y_1\cdots y_{N-1})^m\G_{N-1}(K)(Y).
\end{aligned}
\end{equation}
Moreover,
\[
 \G_N(K)\in\bigoplus_{\lambda\unlhd m\delta_N}F s_\lambda,\qquad
 [m_{m\delta_N}]\G_N(K)=[s_{m\delta_N}]\G_N(K)=C_N(d).
\]
\end{lemma}
\begin{proof}
Write $R(x,y)=K(x,y)/(x-y)$. Fix an ordering
$(w_1,\ldots,w_{N-1})$ of $Y$ and insert $z$ after $w_j$,
where $0\le j\le N-1$.
The product of the factors containing $z$ is $ B_j(z)=\prod_{i=1}^{j}R(w_i,z) \prod_{i=j+1}^{N-1}R(z,w_i)$. Since $K(x,0)=x^{m+1}$ and $K(0,y)=dy^{m+1}$, homogeneity gives
\[
 \lim_{z\to\infty}z^{-m}\bigl(R(w,z),R(z,w)\bigr)=(-d,1),
 \qquad
 \bigl(R(w,0),R(0,w)\bigr)=w^m(1,-d).
\]
\[
 \lim_{z\to\infty}z^{-m(N-1)}B_j(z)=(-d)^j,\qquad
 B_j(0)=(-d)^{N-1-j}(y_1\cdots y_{N-1})^m.
\]
For the chosen ordering $(w_1,\ldots,w_{N-1})$, inserting $z$ after
the first $j$ entries gives the summand $B_j(z)\prod_{1\le a<b\le N-1}R(w_a,w_b).$
The product over $a<b$ is independent of both $z$ and $j$, and the
two endpoint values computed above depend only on $j$ and the
symmetric product $y_1\cdots y_{N-1}$. Thus we may sum the remaining
product over all orderings of $Y$. Writing $w_a=y_{\sigma(a)}$, we get
\[
\begin{aligned}
 \sum_{\sigma\in S_{N-1}}
 \prod_{1\le a<b\le N-1}R(y_{\sigma(a)},y_{\sigma(b)})
 &=
 \frac{\displaystyle
   \sum_{\sigma\in S_{N-1}}\operatorname{sgn}(\sigma)
   \prod_{1\le a<b\le N-1}K(y_{\sigma(a)},y_{\sigma(b)})}
 {\Delta_{N-1}(Y)}
 =\G_{N-1}(K)(Y),
\end{aligned}
\]
since $\prod_{a<b}(y_{\sigma(a)}-y_{\sigma(b)})
=\operatorname{sgn}(\sigma)\Delta_{N-1}(Y)$.
Every ordering of $(z,Y)$ occurs for exactly one pair $(\sigma,j)$.
Summing over the insertion positions gives
\[
\begin{aligned}
 [z^{m(N-1)}]\G_N(K)(z,Y)
 &=\left(\sum_{j=0}^{N-1}(-d)^j\right)\G_{N-1}(K)(Y),\\
 \G_N(K)(0,Y)
 &=\left(\sum_{j=0}^{N-1}(-d)^{N-1-j}\right)
 (y_1\cdots y_{N-1})^m\G_{N-1}(K)(Y).
\end{aligned}
\]
Reindexing the last sum gives \eqref{eq:kernel-endpoints}.
Let $X^\alpha$ occur in $\prod_{i<j}K(x_i,x_j)$. If two entries of
$\alpha$ coincide, then $\Alt_N X^\alpha=0$. Otherwise, let
$\alpha^+$ be the decreasing rearrangement of $\alpha$ and put
$\lambda=\alpha^+-\delta_N$. Then $\lambda$ is a partition, and the
Schur alternant formula gives $ \frac{\Alt_N X^\alpha}{\Delta_N}=\pm s_\lambda.$ For $1\le k\le N$, let $I$ index the $k$ largest entries of $\alpha$.
Since $K$ is homogeneous of degree $m+1$, each monomial in
$K(x_i,x_j)$ has the form $x_i^a x_j^{m+1-a}$. Its contribution
to $\sum_{\ell\in I}\alpha_\ell$ is exactly $m+1$ if both indices
lie in $I$, at most $m+1$ if exactly one does, and zero otherwise.
There are $\binom{k}{2}$ pairs of the first kind and $k(N-k)$
of the second, so
\[
 \sum_{i=1}^k\lambda_i
 =\sum_{i\in I}\alpha_i-\sum_{i=1}^k(N-i)
 \le (m+1)\left(k(N-k)+\binom{k}{2}\right)-\sum_{i=1}^k(N-i)
 =\sum_{i=1}^k(m\delta_N)_i.
\]
Equality holds for $k=N$ by homogeneity. Hence $\lambda\unlhd m\delta_N$,
and summing the alternants gives
$\G_N(K)\in\bigoplus_{\lambda\unlhd m\delta_N}F s_\lambda$. Finally, by Schur--monomial unitriangularity and
$m\delta_N=(m(N-1),m\delta_{N-1})$, iterating the first identity
in \eqref{eq:kernel-endpoints} from $\G_1(K)=1$ gives
\[
\begin{aligned}
[s_{m\delta_N}]\G_N(K)
&=[m_{m\delta_N}]\G_N(K)
 =[X^{m\delta_N}]\G_N(K)\\[4pt]
&=\left(\sum_{h=0}^{N-1}(-d)^h\right)
  [Y^{m\delta_{N-1}}]\G_{N-1}(K)(Y)
 =\prod_{j=1}^{N}\left(\sum_{h=0}^{j-1}(-d)^h\right)
 =C_N(d).
\end{aligned}
\]
\end{proof}
\noindent\textbf{Convention.}
\begin{enumerate}
\item[\textup{(a)}]
Write $p_n=P_{(n)}(x,y;q,t)$, with $p_0=1$, and
$(a;q)_n=\prod_{j=0}^{n-1}(1-aq^j)$. The one-row formula
\cite[Chapter~VI, \S2, Example~1 and (4.9)]{Mac} gives
\begin{equation}\label{eq:row-prelim}
 p_n(x,y)=\sum_{j=0}^n
 \frac{(q;q)_n(t;q)_j(t;q)_{n-j}}
      {(t;q)_n(q;q)_j(q;q)_{n-j}}x^{n-j}y^j.
\end{equation}

\item[\textup{(b)}]
Assume $[x^{m+1}]K=1$, put $d=[y^{m+1}]K$, and suppose that
$d\ne1$ and $\G_2(K)=(1-d)p_m$. Then $K(x,y)-K(y,x)=(1-d)(x-y)p_m$. We normalize $K$ by setting
\begin{equation}\label{eq:raw-normalization}
 K_{\rm raw}=\frac{2K}{1-d}=S+(x-y)p_m,\qquad
 S(x,y)=\frac{K(x,y)+K(y,x)}{1-d},\qquad
 D=\frac{1+d}{1-d}.
\end{equation}
Since $[x^{m+1}]S=[y^{m+1}]S=D$, we have
\[
 [x^{m+1}]K_{\rm raw}=D+1=\frac{2}{1-d}\ne0,\qquad
 [y^{m+1}]K_{\rm raw}=D-1.
\]
By Lemma~\ref{lem:leading},
\[
 [X^{m\delta_N}]\G_N(K_{\rm raw})
 =(D+1)^{\binom N2}C_N\!\left(\frac{D-1}{D+1}\right).
\]
For $N=2,3$, this gives $2$ and $2(D^2+3)$, respectively.

\item[\textup{(c)}]
For a rational function $g$ regular at $0$, define $\Phi_g(u,v)=g(u)g(v)-g(uv)\bigl(g(u)+g(v)\bigr)$. If $g(v)=-D+c_ev^e+O(v^{e+1})$ with $e\ge1$ and $c_e\ne0$, then
\begin{equation}\label{eq:leading-functional}
 [v^e]\Phi_g=c_e\bigl((1-u^e)g(u)+D(1+u^e)\bigr).
\end{equation}
Thus $[v^e]\Phi_g=0$ gives $g(u)=D(u^e+1)/(u^e-1)$, and
substitution yields $\Phi_g(u,v)=-D^2$.
\end{enumerate}

\section{\texorpdfstring
  {Pair-product factorizations of $P_{m\delta_N}(X;q,t)$}
  {Pair-product factorizations of staircase Macdonald polynomials}}
\label{sec:3}\label{sec:pair-products}

\begin{theorem}\label{t:3.1}\label{thm:pair-products}
Let $m\ge1$ and $q,t\ne0$, and suppose that $q$ is not a root of unity.
Let $p(x,y)$ be symmetric and homogeneous of degree $m$, with
$[x^m]p=[y^m]p=1$. Assume that the coefficients of the monic Macdonald
polynomial $P_{m\delta_N}(x_1,\ldots,x_N)$ are regular at $(q,t)$ for
$N=2,3$. Then
\begin{equation}\label{e:3.1}
 P_{m\delta_N}(X;q,t)=\prod_{1\leq i<j \leq N}p(x_i,x_j)\qquad(N=2,3)
\end{equation}
holds if and only if either $t=q$, $p=(x^{m+1}-y^{m+1})/(x-y)$, or
$(q,t)\in\Disc_m$ with $p=\prod_{h=0}^{m-1}(x-tq^hy)$.
\end{theorem}
\begin{proof}
For $N=2$, \eqref{e:3.1} gives $p(x,y)=P_{(m)}(x,y;q,t)=p_m(x,y)$.
On $t=q$, the Schur specialization and the alternant formula give
\[
 P_{m\delta_N}(X;q,q)
 =s_{m\delta_N}(X)
 =\prod_{1\le i<j\le N}\frac{x_i^{m+1}-x_j^{m+1}}{x_i-x_j}.
\]
Thus $N=2$ forces $p(x,y)=(x^{m+1}-y^{m+1})/(x-y)$, and the
displayed formula verifies the factorization for every $N$. On $t=1$, the monomial specialization gives
$P_\lambda(X;q,1)=m_\lambda(X)$, so $N=2$ forces
$p(x,y)=x^m+y^m$. For $N=3$, evaluating at $(1,1,1)$ gives
\[
 P_{(2m,m,0)}(1,1,1;q,1)
 =m_{(2m,m,0)}(1,1,1)
 =\sum_{\substack{1\le i,j\le3\\i\ne j}}1
 =6,
 \qquad
 \prod_{1\le i<j\le3}p(1,1)
 =(1+1)^3
 =8.
\]
Hence \eqref{e:3.1} cannot hold for both $N=2$ and $N=3$ on $t=1$.
Now assume that $t\notin\{q,1\}$ and that \eqref{e:3.1} holds for
$N=2,3$. We want to show that $(q,t)\in\Disc_m$ and
$p(x,y)=\prod_{h=0}^{m-1}(x-tq^h y)$.
Put $T=tq^m$ and set
$a(z)=\frac{tz-1}{z-1}\frac{p(qz,1)}{p(z,1)}$. By
\eqref{eq:row-prelim} and regularity, $1-tq^{m-1}\ne0$ and
\begin{equation}\label{eq:a-linear-coefficient}
 a(0)=1,\qquad
 [z]a=1-t+(q-1)[z]p(z,1)
     =\frac{(1-t)q^{m-1}(q-t)}{1-tq^{m-1}}\ne0.
\end{equation}
For $N=2,3$, dividing the Macdonald eigenvalue equation by the
pair product gives
\begin{equation}\label{eq:a-eigenvalue}
 \sum_{i=1}^N\prod_{j\ne i}a(x_i/x_j)
 =\frac{M_1^{(N)}P_{m\delta_N}}{P_{m\delta_N}}
 =\sum_{j=0}^{N-1}T^j .
\end{equation}
In rank two, $a(z^{-1})=1+T-a(z)$. Using this in rank three and
putting $b(z)=a(z)-(1+T)/2$ gives
\begin{equation}\label{eq:a-rank-three}
 a(u)a(v)-a(uv)(a(u)+a(v)-1-T)=T,\qquad
 \Phi_b=T-\frac{(1+T)^2}{4}=-\frac{(T-1)^2}{4},
\end{equation}
where $u=x_1/x_2$ and $v=x_2/x_3$. Since $b(0)=-(T-1)/2$
and $[z]b=[z]a\ne0$, \eqref{eq:leading-functional} with $e=1$
gives $a(z)=(Tz-1)/(z-1)$. Comparing $[z]a=1-T$ with
\eqref{eq:a-linear-coefficient} yields
$(q^m-1)(1-t^2q^{m-1})=0$, hence $t^2q^{m-1}=1$. Set $B(z)=\prod_{h=0}^{m-1}(z-tq^h)$. Then
\begin{equation}\label{eq:p-q-shift}
 \frac{p(qz,1)}{p(z,1)}
 =\frac{tq^mz-1}{tz-1}
 =q^m\frac{z-tq^{-1}}{z-tq^{m-1}}
 =\frac{B(qz)}{B(z)}.
\end{equation}
Thus $R(z)=p(z,1)/B(z)$ is regular at zero and
$(q^n-1)[z^n]R=0$ for $n\ge1$. Monicity and the infinite order
of $q$ give $R=1$, so $p(x,y)=\prod_{h=0}^{m-1}(x-tq^h y)$
and $1=p(0,1)=(-t)^m q^{\binom m2}$. This proves
$(q,t)\in\Disc_m$. Conversely, Proposition~\ref{t:3.2} with
$r=m$ and $P_0=1$ gives the product on $\Disc_m$ in every rank.%
\footnote{For even $m$ see \cite[Theorem~3.2]{BL}. For
$m\ge2$ of either parity see \cite[Proposition~6 and Theorem~2]{CDL}
with $(\ell,k,s,\beta)=(1,0,m,N-1)$ for $N\ge2$.
The product also follows from \cite[Lemma~2.3 and Theorem~2.4]{FJMM}
with $(k,r)=(1,m)$ for $m\ge2$.}
The assumed regularity in ranks two and three permits evaluation
at the chosen point.
\end{proof}
\begin{proposition}\label{t:3.2}\label{prop:discriminant-shift}
Let $r,N\ge1$, set $t'=q/t$, and define
$D_{r,N}(X)=\prod_{1\le i<j\le N}\prod_{h=0}^{r-1}(x_i-tq^hx_j)$.
On $\Disc_r$, we have
$\prod_{h=0}^{r-1}(x-tq^hy)=\prod_{h=0}^{r-1}(y-tq^hx)$ and
$[x^r]\prod_{h=0}^{r-1}(x-tq^hy)=[y^r]\prod_{h=0}^{r-1}(x-tq^hy)=1$. Put $\epsilon=(-1)^r$ and parameterize $\Disc_r$ by
$(q,t)=(v^2,\epsilon v^{1-r})$, so $t'=\epsilon v^{r+1}$.
For $m\ge r$, both Macdonald polynomials in the following identity
are canonically regular along their respective parameter curves.
On $\Disc_r$,
\begin{equation}\label{e:3.9}
 P_{m\delta_N}(X;q,t)=D_{r,N}(X)P_{(m-r)\delta_N}(X;q,t').
\end{equation}

For $0\le a\le N$, define
$M_a(q,t)=t^{\binom a2}\sum_{|I|=a}\prod_{i\in I,\,j\notin I}
\frac{tx_i-x_j}{x_i-x_j}\,T_{q,I}$,
where the sum is over subsets $I\subseteq\{1,\ldots,N\}$ and
$T_{q,I}=\prod_{i\in I}T_{q,x_i}$ (see \cite[Chapter~VI, \S3]{Mac}).
Then, on $\Disc_r$, for every rational function $f$ in $X$,
\begin{equation}\label{e:3.10}
 M_a(q,t)(D_{r,N}f)=D_{r,N}M_a(q,t')f.
\end{equation}
\end{proposition}

\begin{proof}
Put $B(x,y)=\prod_{h=0}^{r-1}(x-tq^hy)$. On $\Disc_r$,
$(tq^h)^{-1}=tq^{r-1-h}$ and $\prod_h(-tq^h)=1$, so $B$ is symmetric
and monic at both endpoints. For one shifted variable,
\begin{equation}\label{e:3.11}
 \frac{tx-y}{x-y}\frac{B(qx,y)}{B(x,y)}
 =\frac{tx-y}{x-y}\,q^r\frac{x-tq^{-1}y}{x-t^{-1}y}
 =\frac{t'x-y}{x-y}.
\end{equation}
For $|I|=a$, each pair in $I$ contributes $q^r$ by homogeneity and
each pair crossing $I$ contributes \eqref{e:3.11}. Thus
\[
 \frac{M_a(q,t)(D_{r,N}f)}{D_{r,N}}
 =(tq^r)^{\binom a2}\sum_{|I|=a}
   \prod_{i\in I,\,j\notin I}\frac{t'x_i-x_j}{x_i-x_j}\,T_{q,I}f
 =M_a(q,t')f.
\]
This proves \eqref{e:3.10}.\footnote{The identity \eqref{e:3.10}
is also a finite-product specialization of the operator conjugation
in \cite[(2.8), (2.11)--(2.13)]{NS}.} Under the stated parameterization, Lemma~\ref{lem:staircase-spectrum}
gives regularity of both $P_{m\delta_N}(X;q,t)$ and
$P_{(m-r)\delta_N}(X;q,t')$ and simplicity of the eigenvalue
of $M_1(q,t)$ on $P_{m\delta_N}(X;q,t)$.
Since $tq^m=t'q^{m-r}$, by \eqref{e:3.10} with $a=1$,
\[
 M_1(q,t)\bigl(D_{r,N}P_{(m-r)\delta_N}(X;q,t')\bigr)
 =\left(\sum_{j=0}^{N-1}(tq^m)^j\right)
 D_{r,N}P_{(m-r)\delta_N}(X;q,t').
\]
The product is symmetric and homogeneous of degree $m\binom N2$,
so $D_{r,N}P_{(m-r)\delta_N}(X;q,t')$ is a scalar multiple of
$P_{m\delta_N}(X;q,t)$ by simplicity. Its lexicographic leading
monomial is $X^{r\delta_N}X^{(m-r)\delta_N}=X^{m\delta_N}$ with
coefficient $1$. Comparing leading coefficients gives
\eqref{e:3.9}.\footnote{For even $r$, \cite[Proposition~4]{BF}
proves the shift for an arbitrary partition $\kappa$ in place of
$(m-r)\delta_N$.}
\end{proof}

\section{Kernel classification on the candidate curves}
\label{sec:4}\label{sec:product-kernels}

With $[N]^+_\beta!$ as in Section~\ref{sec:introduction},
\cite[Chapter~III, (1.4)]{Mac} gives 
\begin{equation}\label{e:4.1}
 \Alt_N\prod_{i<j}(Y_i-\beta Y_j)=[N]^+_\beta!\,\Delta_N(Y).
\end{equation}

\begin{lemma}\label{lem:rank-three-kernel}
Let $K\in F[x,y]_{m+1}$ satisfy $[x^{m+1}]K=1$ and
$d=[y^{m+1}]K\ne1$. Set $D=(1+d)/(1-d)$ and
$g(u)=\frac{K(u,1)+K(1,u)}{K(u,1)-K(1,u)}$.
Then $g$ is regular at $0$, with $g(0)=-D$ and
$g(u^{-1})=-g(u)$. Set $u=x_1/x_2$ and $v=x_2/x_3$, and let
$\Phi_g$ be as defined in Section~\ref{sec:preliminaries}. We have
\begin{equation}\label{boundaries:deformed-Sutherland}
 4\G_3(K)(X)
 =\bigl(3-\Phi_g(u,v)\bigr)
   \prod_{1\le i<j\le3}\G_2(K)(x_i,x_j).
\end{equation}
\end{lemma}

\begin{proof}
Homogeneity gives $g(z^{-1})=-g(z)$ and $g(0)=-D$. Write
$a=g(x_1/x_2)$, $b=g(x_1/x_3)$ and $c=g(x_2/x_3)$.
Since $2K(x,y)=(x-y)\G_2(K)(x,y)(1+g(x/y))$, pairing
each ordering with its reversal gives
\[
\begin{aligned}
 \frac{8\G_3(K)}{\prod_{i<j}\G_2(K)(x_i,x_j)}
 &=\sum_{\sigma\in S_3}\prod_{i<j}(1+g(x_{\sigma(i)}/x_{\sigma(j)}))\\
 &=2\big[(1+ab+ac+bc)+(1+ab-ac-bc)+(1-ab-ac+bc)\big]\\
 &=2(3+ab-ac+bc)=2(3-\Phi_g(u,v)).
\end{aligned}
\]
\end{proof}

\begin{theorem}\label{t:4.1}\label{thm:product-kernels}
Let $p$ be symmetric and homogeneous of degree $m\ge1$, with
$[x^m]p=[y^m]p=1$. Let $K\in F[x,y]_{m+1}$ satisfy $[x^{m+1}]K=1$ and
$[y^{m+1}]K=d\ne1$. Then
\[
\G_N(K)=C_N(d)\prod_{i<j}p(x_i,x_j)\qquad(N=2,3)
\]
if and only if $K$ is given by \eqref{eq:intro-fiber} with
the given $p$ and $\beta=-d$.
Each listed kernel $K$ satisfies
$\G_N(K)=[N]^+_\beta!\prod_{i<j}p(x_i,x_j)$ for every $N$.
\end{theorem}

\begin{proof}
The $N=2$ identity gives $\G_2(K)=(1-d)p$. By
\eqref{boundaries:deformed-Sutherland} in Lemma~\ref{lem:rank-three-kernel}
and the $N=3$ identity,
$
3-\Phi_g(u,v)
=\frac{4C_3(d)}{(1-d)^3}
=3+D^2.
$
Thus $\Phi_g=-D^2$ (cf.~\cite[(8)]{Quesne}). Also,
$
\frac{K(x,y)}{(x-y)p(x,y)}
=\frac{1-d}{2}\bigl(1+g(x/y)\bigr).
$
If $g$ is constant, $g(u^{-1})=-g(u)$ gives $g=0$. Hence
$D=0$, $d=-1$, and $K(x,y)=(x-y)p(x,y)$, the listed form
with $e=\beta=1$.

Otherwise, \eqref{eq:leading-functional} gives
$g(u)=D(u^e+1)/(u^e-1)$ for some $e\ge1$, with $D\ne0$. Substituting,
\[
\frac{K(x,y)}{(x-y)p(x,y)}
=\frac{x^e-\beta y^e}{x^e-y^e},
\qquad \beta=\frac{1-D}{1+D}=-d\ne1.
\]
The binomials $x^e-\beta y^e$ and $x^e-y^e$ are coprime, so
$x^e-y^e\mid (x-y)p(x,y)$.

Conversely, for each listed kernel, $\frac{(x-y)p(x,y)}{x^e-y^e}$
is a symmetric polynomial, since both numerator and denominator
change sign under $x\leftrightarrow y$. Applying \eqref{e:4.1}
with $Y_i=x_i^e$ gives
\[
\G_N(K)
=[N]^+_\beta!\prod_{i<j}
  \frac{(x_i-x_j)p(x_i,x_j)}{x_i^e-x_j^e}
  \frac{x_i^e-x_j^e}{x_i-x_j}
=[N]^+_\beta!\prod_{i<j}p(x_i,x_j).
\]
Since $[N]^+_{-d}!=C_N(d)$, this gives the required identities.
\end{proof}

\begin{theorem}\label{t:5.2}
Assume the hypotheses of Theorem~\ref{cor:detection} and fix a curve
$C$ listed for $m$ in \eqref{eq:intro-fiber-list}. Then
$\G_N(K)=C_N(d)P_{m\delta_N}|_C$ holds for $N=2,3,4,5$ if and only if
$K$ is one of the kernels listed for $(m,C)$ in that table.
For each such $K$, the same identity holds for every $N\ge1$.
\end{theorem}
\begin{proof}
For $m=1$, Proposition~\ref{prop:height-one-exhaustion} determines
the possible kernels on $t=1$ and $qt^3=1$.

\medskip
\noindent\textbf{Case 1.} $C=\{t=q\}$ or $C=\Disc_m$.

The Schur alternant formula for $t=q$ and Proposition~\ref{t:3.2}
with $r=m$ for $C=\Disc_m$ give
$P_{m\delta_N}|_C=\prod_{i<j}p(x_i,x_j)$ for all $N\ge1$.
Theorem~\ref{t:4.1} then gives the kernels $K_{e,-d}$ in \eqref{eq:intro-fiber}.
For $\beta=1$ take $e=1$. For $\beta\ne1$, the condition is
$x^e-y^e\mid(x-y)p(x,y)$. On $t=q$, this is equivalent to $e\mid m+1$.
On $\Disc_m$, we have $(tq^h)^2=q^{2h+1-m}$. Since $q$ has infinite
order, $tq^h$ is a root of unity only when $2h+1=m$, and then
$tq^h=-1$. Thus $e\mid\gcd(2,m+1)$. The scalars $C_N(-\beta)$ are
nonzero for all $N\ge1$ exactly when $\beta=1$ or $\beta^j\ne1$
for every $j\ge1$.

Conversely, the listed values of $e$ satisfy the divisibility condition
($x+y$ is a factor of $p(x,y)$ on $\Disc_m$ for odd $m$), so
Theorem~\ref{t:4.1} gives the identities for every $N\ge1$.

\medskip
\noindent\textbf{Case 2.} $t=1$.

At $t=1$ we have $P_{m\delta_N}=m_{m\delta_N}$ \cite[Chapter~VI, (4.14)(v)]{Mac}.
For $m\ge2$ put $U=u^m$ and $V=v^m$. Since
$m_{(2m,m,0)}=\prod_{i<j}(x_i^m+x_j^m)-2(x_1x_2x_3)^m$,
the identities in ranks two and three give
\[
 \Phi_g+D^2
 =\frac{2(D^2+3)UV}{(1+U)(1+V)(1+UV)},\qquad
 D^2+3=\frac{4C_3(d)}{(1-d)^3}\ne0
\]
by \eqref{boundaries:deformed-Sutherland}. Let $e$ be the first
positive exponent in $g(v)=-D+c_ev^e+\cdots$. The displayed
right-hand side excludes constant $g$. The right-hand side has order $m$ in $v$,
so $e\le m$. If $e<m$, then $[v^e]\Phi_g=0$ and
\eqref{eq:leading-functional} forces $\Phi_g=-D^2$, a contradiction.
Thus $e=m$. Writing $c=c_m$ and taking $[v^m]$ gives $ c\bigl((1-U)g(u)+D(1+U)\bigr)=\frac{2(D^2+3)U}{1+U}$. Choose $\zeta^m=1$ with $\zeta\ne1$. Since
$K(\zeta,1)-K(1,\zeta)=2(1-d)(\zeta-1)\ne0$, we may set
$u=\zeta$, obtaining $2Dc=D^2+3$. Substitution back gives
\[
 g(u)=D\frac{U-1}{U+1},\qquad c=2D,\qquad
 4D^2=D^2+3,\qquad D+1=\frac{2}{1-d}\ne0 .
\]
Hence $D=1$, $d=0$, and the rank-two identity gives
$K(x,y)=\frac12(x-y)(x^m+y^m)(1+g(x/y))=x^m(x-y)$.
Conversely, for this kernel in every rank,
$\G_N(K)=\Sym_N(X^{m\delta_N})=m_{m\delta_N}$, since
$\prod_{i<j}K(x_i,x_j)=\Delta_N X^{m\delta_N}$ and $m\ge1$.

\medskip
\noindent\textbf{Case 3.} $m=1$ and $C=\{qt^3=1\}$.

For $m=1$ and $C=\{qt^3=1\}$, let $K(x,y)=(x-ty)(x-t^{-2}y)$.
By Proposition~\ref{prop:height-one-wheel},
$\G_N(K)=C_N(t^{-1})P_{\delta_N}|_C$ for every $N\ge1$.
Since $tK(y,x)=(x-t^{-1}y)(x-t^2y)$, reversal gives
\[
 \G_N\bigl((x-t^{-1}y)(x-t^2y)\bigr)
 =\G_N\bigl(tK(y,x)\bigr)
 =(-t)^{\binom N2}\G_N(K)
 =(-t)^{\binom N2}C_N(t^{-1})P_{\delta_N}|_C
 =C_N(t)P_{\delta_N}|_C.
\]
The last equality follows from
$(-t)^{j-1}\sum_{h=0}^{j-1}(-t^{-1})^h=\sum_{h=0}^{j-1}(-t)^h$
in each factor of $C_N(t^{-1})$.
\end{proof}

\section{Exhaustion of the parameter curves}\label{sec:9}\label{ex:section}
Throughout this section, we assume \eqref{eq:generic-hypotheses} and write
$\bar f=f|_C$. For each $N$ with $2\le N\le5$, we assume that
\begin{equation}\label{eq:curve-rank-hypotheses}
 P_{m\delta_N}\in\mathcal O_C[X]^{S_N},\qquad
 C_N(d)\ne0,\qquad
 \G_N(K)=C_N(d)\overline{P_{m\delta_N}}.
\end{equation}

\begin{proposition}\label{prop:height-one-exhaustion}
For $m=1$, write $K=x^2-Axy+By^2$. Under \eqref{eq:curve-rank-hypotheses},
$C$ and $K$ have one of the forms displayed
for $m=1$ in \eqref{eq:intro-fiber-list}, where on $t=q$ and $t=-1$
the parameter $\beta=-B$ ranges over $\{\beta\in F:C_5(-\beta)\ne0\}$.
\end{proposition}

\begin{proposition}\label{prop:curves-m-ge-three}
For $m\ge2$, \eqref{eq:curve-rank-hypotheses} implies $C\in\{\{t=q\},\{t=1\},\Disc_m\}$.
\end{proposition}

For $m=1$, the equations for $N=3,4$ and two Schur coefficients for
$N=5$ exclude all other curves. For $m\ge2$, the identities for $2\le N\le5$ force the rank-three coefficient in \eqref{boundaries:alpha} to vanish on $C$.
Its factorization then gives $(q-t)(t-1)(1-q^{m-1}t^2)=0$ on $C$. When
$m=2s+1\ge3$, the identity for $N=3$ excludes the component $t=q^{-s}$.
Appendix~\ref{app:boundary-proofs} derives the coefficient identities in ranks three and four.
Appendix~\ref{app:exhaustion-proofs} uses these identities to prove
Propositions~\ref{prop:height-one-exhaustion} and~\ref{prop:curves-m-ge-three}.
Appendix~\ref{app:exact-verification} describes the scripts used to check
the coefficient formulas and polynomial eliminations.

\begin{proof}[Proof of Theorems~\ref{thm:main} and~\ref{cor:detection}]
Propositions~\ref{prop:height-one-exhaustion} and~\ref{prop:curves-m-ge-three}
give the necessary curves for every $m\ge1$. Lemma~\ref{lem:leading}
gives $c_N=C_N(d)$. Under the hypothesis $C_N(d)\ne0$ for every $N$,
Theorem~\ref{t:5.2} gives precisely the kernels in
\eqref{eq:intro-fiber-list} and their identities in all ranks.
For existence, take $K=xp$ on the pair-product curves and
$K=x^m(x-y)$ on $t=1$. In both cases $d=0$ and $C_N(0)=1$ for every
$N$. Proposition~\ref{t:10.2} gives canonical regularity on these
curves. On $qt^3=1$, regularity follows from
Lemma~\ref{lem:wheel-staircase}. Either listed kernel there has
$d=t^{\pm1}$, so $C_N(d)\ne0$ for every $N$ since $t$ is nonconstant.
\end{proof}

\section{Regularity, integrality, and the classification of target partitions}
\label{sec:10}\label{sec:integrality}
\subsection{Regularity and integrality}
\begin{proposition}\label{t:10.2}
For $m,N\ge1$,
\[
 P_{m\delta_N}\in\mathcal O_C[X]^{S_N}
 \qquad\bigl(C\in\{\{t=q\},\{t=1\},\Disc_m\}\bigr),
\]
and
\[
 P_{m\delta_N}(X;q,q)=s_{m\delta_N}(X)\in\ZZ[X]^{S_N},
 \qquad
 P_{m\delta_N}(X;q,1)=m_{m\delta_N}(X)\in\ZZ[X]^{S_N}.
\]
On $\Disc_m$, for $m=2k$ and $m=2s+1$, respectively,%
\footnote{Taking $p=u^{-1}$ in \cite[Theorem~3.2]{BL}
gives \eqref{e:10.2}. For $m,N\ge2$, taking
$(\ell,k,s,\beta)=(1,0,m,N-1)$ in
\cite[Proposition~6 and Theorem~2]{CDL} gives
\eqref{e:10.2}--\eqref{e:10.3} after monic normalization
and pairing reciprocal roots. For $m=1$, see also
\cite[Proposition~3.10]{FJMMT} with $k=1$.}
\begin{align}
 P_{2k\delta_N}(X;u^2,u^{1-2k})
 &=\prod_{i<j}\prod_{a=1}^k
   \bigl(x_i^2-(u^{2a-1}+u^{1-2a})x_ix_j+x_j^2\bigr),
   \label{e:10.2}\\
 P_{(2s+1)\delta_N}(X;q,-q^{-s})
 &=\prod_{i<j}\left((x_i+x_j)\prod_{a=1}^s
   \bigl(x_i^2+(q^a+q^{-a})x_ix_j+x_j^2\bigr)\right).
   \label{e:10.3}
\end{align}
For $b_\lambda\in\{m_\lambda,s_\lambda\}$,
\[
 [b_\lambda]\bigl(P_{m\delta_N}|_{\Disc_m}\bigr)
 \in
 \begin{cases}
   \ZZ[u+u^{-1}], & m=2k,\quad u=tq^k,\\
   \ZZ[q+q^{-1}], & m=2s+1.
 \end{cases}
\]
\end{proposition}
\begin{proof}
On $t=q,1$, Lemma~\ref{lem:staircase-spectrum} gives regularity and
\cite[Chapter~VI, (4.14)(i) and~(v)]{Mac} gives the Schur and monomial specializations.
On $\Disc_m$, Proposition~\ref{t:3.2} with $r=m$ gives regularity and
$P_{m\delta_N}|_{\Disc_m}=\prod_{i<j}\prod_{h=0}^{m-1}(x_i-tq^hx_j)$.
For $h<m-1-h$, the roots $w=tq^h$ and $tq^{m-1-h}=w^{-1}$
give $(x-wy)(x-w^{-1}y)=x^2-(w+w^{-1})xy+y^2$.
For $m=2k$ take $(q,t)=(u^2,u^{1-2k})$ to obtain \eqref{e:10.2}.
For $m=2s+1$ take $t=-q^{-s}$. The unpaired root is $-1$,
giving \eqref{e:10.3}. For $b\ge1$, $v^b+v^{-b}$ lies in
$\ZZ[v+v^{-1}]$ by the recurrence $L_{b+1}=(v+v^{-1})L_b-L_{b-1}$,
with $L_0=2$, $L_1=v+v^{-1}$. The integral unitriangular change of basis
gives the same coefficient ring in the Schur basis.
\end{proof}

\subsection[The wheel curve for m = 1]
  {The case $m=1$ on the curve $qt^3=1$}\label{sec:height-one-wheel}

Put $C=\{qt^3=1\}$, write $(q,t)=(u^{-3},u)$, and set
$K_u(x,y)=(x-u^{-2}y)(x-uy)$. We use the notation of \cite[Section~2]{FJMM}. For parameters
$k,r$ with $t^{k+1}q^{r-1}=1$, a wheel involves $k+1$ variables.
A partition $\mu$ of length at most $N$ is $(k,r,N)$-admissible
if $\mu_i-\mu_{i+k}\ge r$ for $1\le i\le N-k$.
On $C$ we take $(k,r)=(2,2)$. Thus admissibility means
$\mu_i-\mu_{i+2}\ge2$ for $1\le i\le N-2$, and the wheel
condition requires vanishing whenever three variables are
specialized to $z,uz,u^2z$. By symmetry, it suffices to impose
this vanishing on $(x_1,x_2,x_3)=(z,uz,u^2z)$. Define $\mathcal V_1=\QQ(u)$ and $\mathcal V_2=\QQ(u)\cdot(x_1+x_2)$.
For $N\ge3$, define
\[
 \mathcal V_N=
 \left\{
 f\in\bigoplus_{\substack{\mu\unlhd\delta_N\\ \ell(\mu)\le N}}
               \QQ(u)m_\mu
 \;\middle|\;
 f(z,uz,u^2z,x_4,\ldots,x_N)=0
 \right\}.
\]

\begin{lemma}\label{lem:wheel-staircase}
For every $N\ge1$, $P_{\delta_N}\in\mathcal O_C[X]^{S_N}$ and
\[
 P_{\delta_N}|_C
 \in m_{\delta_N}+\sum_{\mu\lhd\delta_N}\QQ(u)m_\mu,
 \qquad
 \mathcal V_N=\QQ(u)\cdot\bigl(P_{\delta_N}|_C\bigr).
\]
\end{lemma}

\begin{proof}
With $v=u^{-1}$ we have $(q,t)=(v^3,v^{-1})$.
Lemma~\ref{lem:staircase-spectrum} with $(a,b,h)=(3,-1,1)$
gives regularity since $ah+2b=1>0$. Hence the monic triangular
expansion of $P_{\delta_N}$ specializes termwise.
For $N=1,2$, the claim follows from $P_{(0)}=1$ and
$P_{(1,0)}(x_1,x_2)=x_1+x_2$.

Suppose $N\ge3$. By \cite[Lemma~2.3 and Theorem~2.4]{FJMM},
the wheel ideal over $\CC(u)$ has a basis consisting of the
specializations $P_\mu|_C$ indexed by $(2,2,N)$-admissible
partitions.
Let $f\in\mathcal V_N$ and write
$f=\sum_\mu c_\mu P_\mu|_C$ in this basis. By homogeneity and
triangularity in the monomial basis, every index with $c_\mu\ne0$
satisfies $|\mu|=|\delta_N|$ and $\mu\unlhd\delta_N$. For such a $\mu$, the first two dominance inequalities give $ \mu_1\le N-1$ and $2\mu_2\le\mu_1+\mu_2\le2N-3$. Since $\mu_2$ is an integer, $\mu_2\le N-2$. Starting from these
two bounds, apply $\mu_{i+2}\le\mu_i-2$ separately to the odd and
even indices to obtain $\mu_i\le N-i$ for every $i$. Since
$|\mu|=|\delta_N|=\sum_{i=1}^N(N-i)$, equality holds in every
coordinate. Thus $\mu=\delta_N$. The partition $\delta_N$ is $(2,2,N)$-admissible, so $P_{\delta_N}|_C$ satisfies the wheel condition and lies in $\mathcal V_N$ by
triangularity. The expansion above now gives
$f=c_{\delta_N}P_{\delta_N}|_C$, with
$c_{\delta_N}=[m_{\delta_N}]f\in\QQ(u)$ by monicity. Therefore $\mathcal V_N=\QQ(u)\cdot\bigl(P_{\delta_N}|_C\bigr)$.
 \end{proof}
\begin{lemma}\label{lem:wheel-kernel}
For every $N\ge1$,
\[
 \G_N(K_u)\in\ZZ[u^{\pm1}][X]^{S_N}\cap\mathcal V_N,
 \qquad
 [X^{\delta_N}]\G_N(K_u)=C_N(u^{-1})\ne0.
\]
\end{lemma}

\begin{proof}
Since $\Delta_N\mid\Alt_N\prod_{i<j}K_u(x_i,x_j)$ in
$\ZZ[u^{\pm1}][X]$ and $([x^2]K_u,[y^2]K_u)=(1,u^{-1})$,
Lemma~\ref{lem:leading} gives
\[
 \G_N(K_u)\in
 \bigoplus_{\mu\unlhd\delta_N}\ZZ[u^{\pm1}]m_\mu,
 \qquad
 [X^{\delta_N}]\G_N(K_u)
 =C_N(u^{-1})
 =\prod_{j=1}^N\left(\sum_{h=0}^{j-1}(-u^{-1})^h\right)\ne0.
\]

For $N\ge3$, set $W=(w_1,\ldots,w_N)=(z,uz,u^2z,x_4,\ldots,x_N)$.
The equalities $w_1=u^{-2}w_3$, $w_2=uw_1$, and $w_3=uw_2$ give $K_u(w_1,w_3)=K_u(w_2,w_1)=K_u(w_3,w_2)=0$. Thus a nonzero product $\prod_{i<j}K_u(w_{\sigma(i)},w_{\sigma(j)})$
would require
$\sigma^{-1}(3)<\sigma^{-1}(1)<\sigma^{-1}(2)<\sigma^{-1}(3)$,
which is impossible. As $\Delta_N(W)\ne0$, it follows that
\[
 \G_N(K_u)(W)
 =\frac{\displaystyle\sum_{\sigma\in S_N}\sgn(\sigma)
        \prod_{i<j}K_u(w_{\sigma(i)},w_{\sigma(j)})}
       {\Delta_N(W)}
 =0.
\]
Thus $\G_N(K_u)\in\ZZ[u^{\pm1}][X]^{S_N}\cap\mathcal V_N$
for every $N\ge1$, the wheel condition being vacuous for $N=1,2$.
\end{proof}

\begin{proposition}\label{prop:height-one-wheel}
For every $N\ge1$,
\begin{equation}\label{eq:height-one-wheel-identity}
 \mathcal V_N=\QQ(u)\cdot\bigl(P_{\delta_N}|_C\bigr),
 \qquad
 \G_N(K_u)=C_N(u^{-1})P_{\delta_N}(X;u^{-3},u).
\end{equation}
\end{proposition}

\begin{proof}
Lemmas~\ref{lem:wheel-staircase} and~\ref{lem:wheel-kernel} give
\eqref{eq:height-one-wheel-identity} by comparison of the coefficients
of $X^{\delta_N}$.
\end{proof}

Write $B(x,y)=(x-uy)(x-u^{-1}y)$ and $B_{ij}=B(x_i,x_j)$.
For $N=2n$, the Pfaffian of \cite[Section~3.1.2]{FZJ} with
$(\ell,k)=(2,1)$ and their $q^{-2}=u$ gives
\[
 \Delta_N(X)P_{\delta_N}(X;u^{-3},u)
 =\sum_M\sgn(M)
   \prod_{(i,j)\in M}(x_i^2-x_j^2)
   \prod_{\substack{i<j\\(i,j)\notin M}}B_{ij},
\]
where $M$ runs over perfect matchings, with each pair written $i<j$.
For $Z=(z_1,\ldots,z_j)$, stability and the rectangular shift
\cite[Chapter~VI, \S4, in particular (4.17)]{Mac} give $ P_{\delta_{j+1}}(Z,0;u^{-3},u)
 =\left(\prod_{i=1}^j z_i\right)P_{\delta_j}(Z;u^{-3},u)$.

\begin{proposition}\label{prop:wheel-integral-coefficients}
For every $N\ge1$,
\[
 P_{\delta_N}(X;u^{-3},u)\in\ZZ[u+u^{-1}][X]^{S_N}.
\]
\end{proposition}

\begin{proof}
Since $B_{ij}=x_i^2-(u+u^{-1})x_ix_j+x_j^2$, the matching
expansion gives
\[
 \Delta_{2n}(X)P_{\delta_{2n}}(X;u^{-3},u)
 \in\ZZ[u+u^{-1}][X].
\]
This alternating polynomial vanishes at $x_i=x_j$ for every $i<j$.
Since the $x_i-x_j$ are pairwise nonassociated primes in
$\ZZ[u+u^{-1}][X]$, their product $\Delta_{2n}(X)$ divides it
in the same ring. Hence $P_{\delta_{2n}}(X;u^{-3},u)\in\ZZ[u+u^{-1}][X]^{S_{2n}}$. Taking $Z=(z_1,\ldots,z_{2n-1})$ in the preceding stability and
shift identity gives $(z_1\cdots z_{2n-1})P_{\delta_{2n-1}}(Z;u^{-3},u)
 =P_{\delta_{2n}}(Z,0;u^{-3},u)\in\ZZ[u+u^{-1}][Z]$. Multiplication by $z_1\cdots z_{2n-1}$ preserves the coefficients, so
$P_{\delta_{2n-1}}(Z;u^{-3},u)\in\ZZ[u+u^{-1}][Z]^{S_{2n-1}}$.
\end{proof}

Propositions~\ref{t:10.2} and~\ref{prop:wheel-integral-coefficients},
together with regularity on $qt^3=1$ from Lemma~\ref{lem:wheel-staircase},
prove Theorem~\ref{thm:integral-intro}.

\subsection{Arbitrary target partitions}\label{sec:arbitrary-targets}

\begin{proof}[Proof of Corollary~\ref{cor:arbitrary-targets}]
\textup{(a)} Assume that the regularity and proportionality conditions
hold for every $N\ge1$. Put $H=K/(xy)^a$. By maximality of $a$,
$xy\nmid H$. If $H$ were constant, then $K$ would be symmetric and
$\G_2(K)=0$. Thus $h=\deg H-1=m-2a\ge0$, so
$a\le\lfloor m/2\rfloor$. After scaling $K$ and, if necessary,
exchanging $x$ and $y$, we may assume $[x^{h+1}]H=1$. Write $e_N=x_1\cdots x_N$ and $b_N=a(N-1)$. Since
$\G_N(K)=e_N^{b_N}\G_N(H)$ and the monomial $X^{\lambda^{(N)}}$
occurs in $\G_N(K)$, we have $\lambda_N^{(N)}\ge b_N$.
Hence $\mu^{(N)}=\lambda^{(N)}-(b_N^N)$ is a partition.
The rectangular shift \cite[Chapter~VI, (4.17)]{Mac} gives
$P_{\lambda^{(N)}}=e_N^{b_N}P_{\mu^{(N)}}$. Removing the common
monomial factor therefore gives
\[
 P_{\mu^{(N)}}\in\mathcal O_C[X]^{S_N},\qquad
 \G_N(H)=c_N\bigl(P_{\mu^{(N)}}|_C\bigr)
 \quad\text{for some }c_N\in F^\times.
\]
By monicity and triangularity, the lexicographic leading monomial
of $\G_N(H)$ is $X^{\mu^{(N)}}$. If $\mu_N^{(N)}=0$, this monomial
survives at $x_N=0$. If $\mu_N^{(N)}>0$, the rectangular shift shows
that $e_N$ divides $\G_N(H)$. Put
$d=[y^{h+1}]H$ and $\sigma_N=\sum_{j=0}^{N-1}(-d)^j$.
Fix $N\ge2$ with $\sigma_N\ne0$, and write $Y=(y_1,\ldots,y_{N-1})$.
The two endpoint formulas \eqref{eq:kernel-endpoints} give
\[
\begin{aligned}
 [z^{h(N-1)}]\G_N(H)(z,Y)
 &=\sigma_N\G_{N-1}(H)(Y)\ne0,\\
 \G_N(H)(Y,0)
 &=\sigma_N(y_1\cdots y_{N-1})^h\G_{N-1}(H)(Y)\ne0.
\end{aligned}
\]
In the first identity, $h(N-1)$ is the highest possible $z$-degree.
In the second, nonvanishing forces $\mu_N^{(N)}=0$, so setting the
last variable to zero preserves the leading monomial. Comparing
leading exponents in the two identities gives $\bigl(h(N-1),\mu^{(N-1)}\bigr)
 =\mu^{(N)} =\bigl(\mu^{(N-1)}+(h^{N-1}),0\bigr)$. Reading from the last component, we see that $\mu^{(N-1)}$ ends
in $0$ and its consecutive parts differ by $h$. Thus
$\mu^{(N-1)}=h\delta_{N-1}$ and $\mu^{(N)}=h\delta_N$.
If $\sigma_N=0$, then $\sigma_{N+1}=1-d\sigma_N=1$, so the same comparison at
rank $N+1$ still gives $\mu^{(N)}=h\delta_N$. Since $\G_1(H)=1$,
the conclusion holds in every rank. Lemma~\ref{lem:leading} now gives
\[
 \lambda^{(N)}=h\delta_N+(b_N^N),\qquad
 c_N=[X^{h\delta_N}]\G_N(H)=C_N(d)\ne0.
\]
For $h\ge1$, Theorems~\ref{thm:main} and~\ref{cor:detection}
give exactly the pairs $(C,H)$ in \eqref{eq:intro-fiber-list}
with $m=h$. For $h=0$, write $H=x-\beta y$. By \eqref{e:4.1},
$\G_N(H)=\prod_{j=1}^N(1+\beta+\cdots+\beta^{j-1})$, which is
nonzero for every $N$ precisely when $\beta=1$ or $\beta^j\ne1$
for every $j\ge1$. Conversely, each listed $H$ satisfies the two
target conditions for $h\delta_N$. Multiplication by $e_N^{b_N}$
then gives both conditions for $K=(xy)^aH$ and
$\lambda^{(N)}=h\delta_N+(b_N^N)$.

\smallskip
\noindent\textup{(b)} If $m=2r$, take $K=(xy)^r x$. Then
$\G_N(K)=e_N^{r(N-1)}=P_{((r(N-1))^N)}|_C$ on every curve
satisfying \eqref{eq:generic-hypotheses}. If $m=2s+1$, the possible
values of $h=m-2a$ are $2j+1$ for $0\le j\le s$. Taking the union
of the corresponding lists in \textup{(a)} gives the $s+4$ distinct
curves $t=q$, $t=1$, $qt^3=1$, and $tq^j=-1$ for $0\le j\le s$.

\smallskip
\noindent\textup{(c)} By the rectangular shift,
$P_{\lambda^{(N)}}|_C=e_N^{b_N}(P_{h\delta_N}|_C)$.
Multiplication by $e_N^{b_N}$ sends $m_\nu$ to $m_{\nu+(b_N^N)}$
and $s_\nu$ to $s_{\nu+(b_N^N)}$, preserving the coefficients in
both bases. For $h\ge1$, the stated coefficient rings therefore
follow from Theorem~\ref{thm:integral-intro}. For $h=0$,
the specialization is $e_N^{b_N}$ since $P_0=1$.
\end{proof}

\appendix
\section{Coefficient identities and proofs for Section~\ref{sec:9}}\label{app:proofs}
Throughout this appendix, write $\bar f=f|_C$ whenever the restriction is
defined, with restriction taken coefficientwise for polynomials and
formal power series. In identities explicitly stated on $C$, the bars
may be omitted.

\subsection{Necessary conditions for
  \texorpdfstring
    {$\mathcal G_N(K)=C_N(d)P_{m\delta_N}|_C$}
    {the kernel identities}}
\label{sec:boundaries}\label{app:boundary-proofs}

Use the two-variable rows $p_n$ from Section~\ref{sec:preliminaries} and put
\begin{equation}\label{boundaries:a-j}
 a_j(X)=\prod_{i=0}^{j-1}
 \frac{(1-tq^i)(1-Xq^{-i})}{(1-q^{i+1})(1-tXq^{-i-1})},
 \qquad
 \eta(X)=\frac{(X-1)(q-Xt^2)}{(q-Xt)(Xt-1)}.
\end{equation}
By \eqref{eq:row-prelim}, $a_j(q^n)=[x^{n-j}y^j]p_n$ for $0\le j\le n$.
The Pieri rule \cite[Chapter~VI, (6.24)(iv)]{Mac} gives, for $n\ge1$,
\begin{equation}\label{boundaries:Pieri2}
 (x+y)p_n=p_{n+1}+\eta(q^n)xy\,p_{n-1},\qquad
 \eta(q^n)=1+a_1(q^n)-a_1(q^{n+1}).
\end{equation}

Set $u=x/y$, $v=y/z$ and
\[
 \mathcal R(u,v)
 =\frac{P_{(2m,m,0)}(x,y,z;q,t)}{p_m(x,y)p_m(x,z)p_m(y,z)}
 =\frac{v^{-m}P_{(2m,m,0)}(uv,v,1;q,t)}
        {p_m(u,1)p_m(uv,1)p_m(v,1)}.
\]
If $p_m,P_{(2m,m,0)}$ are regular along $C$, then triangularity gives
$\deg_z P_{(2m,m,0)}\le2m$, and homogeneity gives
$v^{-m}P_{(2m,m,0)}(uv,v,1)=v^{2m}P_{(2m,m,0)}(u,1,v^{-1})\in\mathcal O_C[u,v]$.
The denominator has constant term $1$, so $\mathcal R\in\mathcal O_C[[u,v]]$
and its coefficients may be restricted termwise.

Fix a homogeneous kernel $K(x,y)$ of degree $m+1$ with
$[x^{m+1}]K=1$, and put $d=[y^{m+1}]K$. Throughout this subsection, assume that
\[
 \mathcal G_N(K)=C_N(d)P_{m\delta_N}|_C,
 \qquad C_N(d)\ne0
 \qquad(N=2,3).
\]
\eqref{eq:raw-normalization} and \eqref{boundaries:deformed-Sutherland} give
$D^2+3\ne0$ and, on $C$,
\begin{equation}\label{boundaries:residual}
 \Phi_g=3-(D^2+3)\mathcal R,\qquad
 g(u)=\frac{S(u,1)}{(u-1)p_m(u,1)}.
\end{equation}
Write $r_j=[u^j]g$ and $R_j=[v^j]\mathcal R$. Since $g(0)=-D$,
expansion of $\Phi_g$ gives
\begin{equation}\label{boundaries:phi-coefficients}
 [v^j]\Phi_g
 =r_j\bigl((1-u^j)g(u)+D(1+u^j)\bigr)
  -\sum_{i=1}^{j-1}u^i r_i r_{j-i}
 \qquad(j\ge1).
\end{equation}
Put $h_j=1+u+\cdots+u^{j-1}$. Subtracting $r_jh_j[v]\Phi_g$
from $r_1[v^j]\Phi_g$ cancels $g(u)$, since $(1-u)h_j=1-u^j$.
Using $(1+u)h_j-1-u^j=2\sum_{i=1}^{j-1}u^i$ and
\eqref{boundaries:residual} gives
\begin{equation}\label{eq:row-projection}
 r_1\bar R_j-r_jh_j\bar R_1
 =\frac{r_1}{D^2+3}\sum_{i=1}^{j-1}(2Dr_j+r_i r_{j-i})u^i
 \qquad(j\ge1).
\end{equation}

\begin{proposition}\label{boundaries:first}
Assume $p_m,P_{(2m,m,0)}$ are regular along $C$. Put
$T_1=[z^{2m-1}]P_{(2m,m,0)}-a_1(q^m)(x+y)p_m$.

\begin{enumerate}
\item[\textup{(a)}]
Then $T_1\in\mathcal O_C[x,y]$ and
\begin{equation}\label{boundaries:B1}
 T_1=([x^my]T_1)xy\,p_{m-1},\qquad
 [v]\mathcal R=\frac{T_1(u,1)}{p_m(u,1)}.
\end{equation}
In particular,
\begin{equation}\label{boundaries:alpha}
 [x^my]T_1
 =-\frac{q^{m+1}(q^m-1)(q-t)(t-1)(q-q^mt^2)}
 {(q-1)(q-q^mt)^2(q-q^{2m}t^2)}.
\end{equation}

\item[\textup{(b)}]
If $\bar T_1\ne0$, then $[u]g(u)\ne0$ and
\begin{equation}\label{boundaries:first-complete-normal}
 \begin{aligned}
 S(x,y)&=D(x+y)\bar p_m(x,y)
       +\frac{D^2+3}{[u]g(u)}\bar T_1(x,y),\\
 ([u]g(u))\bigl([u]g(u)+2D\bigr)
 & =-(D^2+3)[x^my]\bar T_1.
 \end{aligned}
\end{equation}

\item[\textup{(c)}]
If $[x^my]\bar T_1\ne0$, then $p_{m-1}\in\mathcal O_C[x,y]$ and
\begin{equation}\label{boundaries:normal-raw}
 S=D(x+y)\bar p_m-\bigl([u]g(u)+2D\bigr)xy\,\bar p_{m-1}.
\end{equation}
The normalized kernel is
\begin{equation}\label{eq:boundary-kernel}
 K=(x+dy)\bar p_m-\frac{[u]g(u)+2D}{D+1}xy\,\bar p_{m-1}.
\end{equation}

\item[\textup{(d)}]
If $q$ has infinite order on $C$, then
\begin{equation}\label{boundaries:first-parameter-units}
 q-q^{2m}t^2\in\mathcal O_C^{\times},\qquad
 m\ge2\ \Longrightarrow\ q-q^mt\in\mathcal O_C^{\times}.
\end{equation}

\item[\textup{(e)}]
If $q$ has infinite order on $C$ and $m\ge2$, then $[x^my]T_1$
vanishes on $C$ precisely when
$(q-t)(t-1)(q-q^mt^2)$ does. Otherwise $\eta(q^{m-1})$ is regular
and $\eta(q^{m-1})-1$ and $q^2-q^mt$ are units.
\end{enumerate}
\end{proposition}

\begin{proof}[Proof of Proposition~\ref{boundaries:first}]
Put $P=P_{(2m,m,0)}$, $Z=q^m$, $c=a_1(Z)$ and $\alpha=[x^my]T_1$.
Since $c=[x^{m-1}y]p_m\in\mathcal O_C$, the defining difference for
$T_1$ is regular.

\smallskip
\noindent\textup{(a)}
Horizontal-strip branching \cite[Chapter~VI, (7.9$^{\prime}$) and (7.14$^{\prime}$)]{Mac}
gives $[z^{2m}]P=p_m$. In the next row the interlacing partitions are
$(m+1,0)$ and $(m,1)$, so branching and \eqref{boundaries:Pieri2} give
\[
 \begin{aligned}
 T_1&=c\bigl(p_{m+1}-(x+y)p_m\bigr)+a_1(tZ^2)\eta(Z)xy\,p_{m-1}\\
    &=\eta(Z)\bigl(a_1(tZ^2)-c\bigr)xy\,p_{m-1}=\alpha xy\,p_{m-1},
 \end{aligned}
\]
where $[x^{m-1}]p_{m-1}=1$. Substitution of \eqref{boundaries:a-j} yields
\begin{equation}\label{app:eq-first-factor}
 \alpha=\eta(Z)\bigl(a_1(tZ^2)-c\bigr)
 =-\frac{qZ(Z-1)(q-t)(t-1)(q-Zt^2)}
 {(q-1)(q-Zt)^2(q-Z^2t^2)}.
\end{equation}
Since $p_m(uv,1)p_m(v,1)=1+c(1+u)v+O(v^2)$, division of the two
branching rows gives $p_m(u,1)R_1=T_1(u,1)$.

\smallskip
\noindent\textup{(b)--(c)}
Set $r=r_1$ and $L=D^2+3\ne0$. Taking $[v]$ and $[uv]$ in
\eqref{boundaries:residual} and using \eqref{boundaries:B1}
and \eqref{boundaries:phi-coefficients} gives
\[
 \begin{aligned}
 L\bar T_1(u,1)&=-\bar p_m(u,1)[v]\Phi_g
   =r\bigl(S(u,1)-D(1+u)\bar p_m(u,1)\bigr),\\
 L\bar\alpha&=L[uv]\overline{\mathcal R}=-[uv]\Phi_g=-r(r+2D).
 \end{aligned}
\]
If $\bar T_1\ne0$, the first identity gives $r\ne0$ and homogenizes to
\eqref{boundaries:first-complete-normal}. If $\bar\alpha\ne0$, then
$xy\,p_{m-1}=T_1/\alpha$ is regular, and the two identities give
\[
 S-D(x+y)\bar p_m=\frac{L\bar T_1}{r}
 =\frac{L\bar\alpha}{r}xy\,\bar p_{m-1}=-(r+2D)xy\,\bar p_{m-1}.
\]
Now $(D+1)K=S+(x-y)\bar p_m$ and $d=(D-1)/(D+1)$ give
\eqref{eq:boundary-kernel}.

\smallskip
\noindent\textup{(d)--(e)}
Assume $q$ has infinite order. Since $\alpha\in\mathcal O_C$, clearing
\eqref{app:eq-first-factor} shows that a zero of its denominator on $C$
forces $(q-t)(t-1)(q-Zt^2)=0$. If $Z^2t^2=q$, then
$t^2=q^{1-2m}\notin\{1,q^2\}$ and $Zt^2=q/Z\ne q$.
If $Zt=q$ with $m\ge2$, then $t=q^{1-m}\notin\{1,q\}$
and $Zt^2=qt\ne q$. These contradictions prove
\eqref{boundaries:first-parameter-units}. For part \textup{(e)}, take $m\ge2$.
The numerator of \eqref{app:eq-first-factor} gives the claimed zero criterion.
If $\bar\alpha\ne0$, part \textup{(c)} and \eqref{boundaries:Pieri2} give
$\eta(Z/q)=1+a_1(Z/q)-c\in\mathcal O_C$, and \eqref{boundaries:a-j} gives $(\eta(Z/q)-1)(q-Zt)(q^2-Zt)=qZ(q-t)(t-1)\in\mathcal O_C^\times$.

Each factor on the left is therefore a unit.
\end{proof}

In \eqref{boundaries:B1}, a zero of $[x^my]T_1$ along $C$
can cancel a pole of $p_{m-1}$. Thus $T_1|_C$ can be
nonzero even when $([x^my]T_1)|_C=0$. We next compare the higher
coefficients of $\mathcal R$ in rank three
and one Schur coefficient in rank four.

\begin{proposition}\label{boundaries:second}\label{boundaries:fourth}
Let $m\ge1$ and put $Z=q^m$ and $\alpha=[x^my]T_1$.

\begin{enumerate}
\item[\textup{(a)}]
For $m\ge2$, put $\theta=\eta(Z/q)$ and
\[
 W=\frac{(1+u)p_{m-1}(u,1)}{p_m(u,1)}-1,\qquad
 U=\frac{(1+a_1(Z))\alpha
          -\eta(Z)(a_2(tZ^2)-a_2(Z))}{\theta-1}.
\]
By \eqref{boundaries:B1}, $(1+u)R_1-\alpha u=\alpha uW$. Moreover,
\begin{equation}\label{boundaries:second-target}
 R_2-u[u]R_2=(\alpha-(\theta-1)U)uW,
 \qquad [u]R_2=\alpha(\theta-1).
\end{equation}
If $p_m,P_{(2m,m,0)}$ are regular along $C$, $q$ has infinite
order on $C$, and $\bar\alpha\ne0$, then $W\in\mathcal O_C[[u]]$.
If also $\bar W\ne0$, then $U\in\mathcal O_C$ and
\[
 \bar U=\frac{([u]g(u)+2D)^2}{D^2+3}.
\]

\item[\textup{(b)}]
For $m\ge3$, put
$f_0=u(1+u), f_1=(1+u+u^2)R_1, f_2=uR_1$.
Two-variable Pieri gives
\begin{equation}\label{boundaries:third-row}
 R_3=af_0+bf_1+Ef_2,\qquad a,b,E\in\QQ(q,t),
\end{equation}
where $E$ is given in \eqref{app:eq-odd-third-row}.
Write $[\varphi_0,\varphi_1,\varphi_2]
=\det([u^i]\varphi_j)_{1\le i\le3,\,0\le j\le2}$.
If $p_m,P_{(2m,m,0)}$ are regular along $C$ and $\bar T_1\ne0$, then
\begin{equation}\label{uniform:third-product}
 0=\overline{[f_0,f_1,R_3]}
 =-\overline{E\alpha^2\theta\eta(Z/q^2)}.
\end{equation}

\item[\textup{(c)}]
If $p_m$, $P_{(2m,m,0)}$, and $P_{(3m,2m,m,0)}$
are canonically regular along $C$, then
\[
 Q=\alpha\,\frac{(Z-1)(q-Zt^2)(Z^2t^2+q)}
                  {(q-Zt)(q-Z^3t^3)}
 \in\mathcal O_C.
\]
If also $\bar\alpha\ne0$ and the same kernel satisfies
$\G_N(K)=C_N(d)\overline{P_{m\delta_N}}$ with $C_N(d)\ne0$ for
$N=2,3,4$, then
\begin{equation}\label{boundaries:N4-raw}
 \bar\alpha D\bigl([u]g(u)+2D\bigr)+(D^2+1)\bar Q=0.
\end{equation}
If further $m\ge2$, $q$ has infinite order on $C$, and $\bar W\ne0$,
put $V=-(\alpha+U)/2$. Then
\begin{equation}\label{eq:curve-obstruction}
 \mathcal F=3\alpha UV-(U+2V^2)Q\in\mathcal O_C,
 \qquad \overline{\mathcal F}=0.
\end{equation}
\end{enumerate}
\end{proposition}

\begin{proof}[Proof of Proposition~\ref{boundaries:second}]
Write $p_j=p_j(u,1)$, $e=1+u$, $c=a_1(Z)$ and $L=D^2+3\ne0$.

\smallskip
\noindent\textup{(a)}
Put $H=\alpha-(\theta-1)U=\eta(Z)(a_2(tZ^2)-a_2(Z))-c\alpha$.
The \hyperref[app:code-diagonal]{second-row calculation} gives
$p_mR_2=\alpha(\theta-1)u p_m+\theta H u^2p_{m-2}$. By
\eqref{boundaries:Pieri2}, $\theta u p_{m-2}=ep_{m-1}-p_m$, so
\begin{equation}\label{app:eq-second-target}
 R_2-\alpha(\theta-1)u
 =H\frac{\theta u^2p_{m-2}}{p_m}
 =HuW\in u^2\QQ(q,t)[[u]].
\end{equation}
This gives \eqref{boundaries:second-target}. Under the regularity and
infinite-order hypotheses with $\bar\alpha\ne0$,
Proposition~\ref{boundaries:first} gives $p_{m-1}\in\mathcal O_C[u]$
and $\theta-1\in\mathcal O_C^\times$. Thus $W\in\mathcal O_C[[u]]$
since $p_m(0)=1$. If $\bar W\ne0$, some coefficient of $W$ is a unit,
so $HuW=R_2-u[u]R_2\in\mathcal O_C[[u]]$ gives $H,U\in\mathcal O_C$.

Put $r=r_1$. By \eqref{boundaries:first-complete-normal},
$L\bar\alpha=-r(r+2D)\ne0$. Substituting $eR_1=\alpha u(1+W)$
and \eqref{app:eq-second-target} into \eqref{eq:row-projection}
for $j=2$ and dividing by $u$ gives
\[
 \bar\alpha\bigl(r(\bar\theta-1)-r_2\bigr)
 +(r\bar H-r_2\bar\alpha)\bar W
 =\frac rL(2Dr_2+r^2).
\]
Since $\bar W(0)=0$ and $\bar W\ne0$, its nonconstant part gives
$r\bar H=r_2\bar\alpha$, while the constant term, using
$L\bar\alpha=-r(r+2D)$, gives $r_2-r=(r+2D)(\bar\theta-1)$. Thus
\[
 \bar U=\frac{\bar\alpha(r-r_2)}{r(\bar\theta-1)}
 =-\frac{\bar\alpha(r+2D)}r=\frac{(r+2D)^2}{L}.
\]

\smallskip
\noindent\textup{(b)}
Put $h=1+u+u^2$ and $\eta_i=\eta(Zq^i)$. The third branching row
is a linear combination of $u^jp_{m+3-2j}$, $0\le j\le3$.
Reducing by \eqref{boundaries:Pieri2} and dividing by
$p_m(v,1)p_m(uv,1)$ as a series in $v$ gives
$p_mR_3=auep_m+\alpha u(bh+Eu)p_{m-1}$, with
\begin{equation}\label{app:eq-odd-third-row}
 E=-\frac{Z^3q^3(q-t)(q^2-t)(q^3-t)(t-1)(qt-1)(q^2t-1)}
 {(q-1)^2(q+1)(q^2+q+1)(q-Zt)(q^2-Zt)(q^3-Zt)(q+Zt)(q^3-Z^2t^2)}
\end{equation}
by the \hyperref[app:code-diagonal]{third-row calculation}.
Since $p_mR_1=\alpha u p_{m-1}$, this is \eqref{boundaries:third-row}.
If $\bar T_1\ne0$, then $r_1\ne0$ by \eqref{boundaries:first-complete-normal}.
Taking $j=3$ in \eqref{eq:row-projection} now gives
\begin{equation}\label{eq:third-row-projection}
 \bar R_3-(r_3/r_1)\bar f_1=\frac{2Dr_3+r_1r_2}{L}\,f_0 .
\end{equation}
In particular $\overline{[f_0,f_1,R_3]}=0$. Applying
\eqref{boundaries:Pieri2} twice gives
$\theta\eta_{-2}u^2p_{m-3}=(e^2-\theta u)p_{m-1}-ep_m$, or
\[
 f_1-\alpha f_0+(1-\theta)f_2
 =\alpha\theta\eta_{-2}u^3p_{m-3}/p_m .
\]
Since $f_0=u+O(u^2)$, $f_2=\alpha u^2+O(u^3)$ and $p_j(0)=1$,
multilinearity yields
\[
 [f_0,f_1,R_3]=E[f_0,f_1,f_2]
 =E\alpha\theta\eta_{-2}[f_0,u^3p_{m-3}/p_m,f_2]
 =-E\alpha^2\theta\eta_{-2}.
\]
Restricting the determinant gives \eqref{uniform:third-product}.

\smallskip
\noindent\textup{(c)}
Under regularity in ranks two through four, the branching rows give
\begin{equation}\label{app:eq-fourth-target}
 \begin{aligned}
 Q&=\frac{(Z-1)(q-Zt^2)(Z^2t^2+q)}{(q-Zt)(q-Z^3t^3)}\,\alpha\\
  &=[s_{(2m,m,1)}][z^{3m-1}]P_{(3m,2m,m,0)}
    -c^3-(2c+1)\alpha\in\mathcal O_C .
 \end{aligned}
\end{equation}
Under the rank identities and $\bar\alpha\ne0$, insert
\eqref{eq:boundary-kernel} in $\G_4$ and use
\eqref{boundaries:first-complete-normal}. The
\hyperref[app:code-rankfour]{rank-four coefficient calculation} gives
\begin{equation}\label{app:eq-fourth-residual}
 \begin{aligned}
 0&=[s_{(2m,m,1)}][z^{3m-1}]
    \bigl(\G_4(K)-C_4(d)\overline{P_{(3m,2m,m,0)}}\bigr)\\
  &=-\tfrac12(1-d)^3C_3(d)
     \bigl(\bar\alpha D(r_1+2D)+(D^2+1)\bar Q\bigr).
 \end{aligned}
\end{equation}
Since $(1-d)^3C_3(d)\ne0$, this is \eqref{boundaries:N4-raw}.
Under the remaining hypotheses, $Q,U,V\in\mathcal O_C$. Part~\textup{(a)}
and \eqref{boundaries:first-complete-normal} give
$\bar U=(r_1+2D)^2/L$ and
$\bar V=-(\bar\alpha+\bar U)/2=-D(r_1+2D)/L$, whence
\begin{equation}\label{app:eq-fourth-scalar}
 \frac{3\bar U}{L}\bigl(-D(r_1+2D),D^2,1\bigr)
 =(3\bar U\bar V,3\bar V^2,\bar U-\bar V^2).
\end{equation}
Taking the scalar product with $(\bar\alpha,-\bar Q,-\bar Q)$ yields
$\overline{\mathcal F}=-(3\bar U/L)
(\bar\alpha D(r_1+2D)+(D^2+1)\bar Q)=0$ by \eqref{boundaries:N4-raw}.
\end{proof}

\subsection{Proofs for Section~\ref{sec:9}}\label{app:exhaustion-proofs}

Assume the hypotheses of Section~\ref{sec:9}. Recall $\alpha$ and $W$ from Proposition~\ref{boundaries:second}. The table below summarizes the case analysis used to determine which
parameter curves $C$ can occur.
\begin{center}
\small
\renewcommand{\arraystretch}{1.15}
\begin{tabular}{@{}
  >{\raggedright\arraybackslash}p{.31\linewidth}
  c
  >{\raggedright\arraybackslash}p{.52\linewidth}
  @{}}
\toprule
Case & Ranks & Argument \\
\midrule
$m=1$, $t=q$ or $t=-1$
  & $2,3$
  & Determine the kernels on these two curves. \\
$m=1$, $(t+1)(q-t)\ne0$
  & $3,4,5$
  & Use the equations for $N=3,4$ and two Schur coefficients for $N=5$. \\
$m\ge2$, $\bar\alpha\ne0$, $\bar W=0$
  & $2,3,4,5$
  & Reduce to $m=1$ using the shift in Proposition~\ref{t:3.2},
    then apply Proposition~\ref{prop:height-one-exhaustion}. \\
$m\ge2$, $\bar\alpha\ne0$, $\bar W\ne0$
  & $3,4$
  & Combine the rank-four obstruction with a Schur coefficient for
    $m=2$ or a rank-three determinant for $m\ge3$. \\
$m\ge2$, $\bar\alpha=0$
  & $3$
  & Use the identity for $N=3$ to exclude the remaining odd component. \\
\bottomrule
\end{tabular}
\end{center}

At every rank satisfying \eqref{eq:curve-rank-hypotheses}, the Macdonald
eigenvalue equation gives, for $\ell(\lambda)\le N$,
\begin{equation}\label{eq:curve-schur-residual}
 [s_\lambda](M_1^{(N)}-E_{m\delta_N}^{(N)})\G_N(K)
 =C_N(d)[s_\lambda]\overline{(M_1^{(N)}-E_{m\delta_N}^{(N)})P_{m\delta_N}}=0 .
\end{equation}

For $m=1,2$ we use the following criterion. Write $\deg$ for total
degree and $\rho f=f(w,1-w)\bmod 11$ for $f\in\ZZ[q,t]$. If
$F_1,F_2\in\ZZ[q,t]$, then
\begin{equation}\label{lem:curve-resultant}
 \left.
 \begin{aligned}
  \deg_w\rho F_i&=\deg F_i \qquad(i=1,2),\\
  \gcd(\rho F_1,\rho F_2)&=1
 \end{aligned}
 \right\}
 \ \Longrightarrow\
 F_1,F_2\ \text{have no common curve of zeros in }(\CC^\times)^2.
\end{equation}
Indeed, for $f_i(w)=F_i(w,1-w)$ the hypotheses give
$\deg_w f_i=\deg_w\rho F_i=\deg F_i$ and
$\Res_w(f_1,f_2)\not\equiv0\pmod{11}$. A common curve would give a
common irreducible factor $h\in\CC[q,t]$ of positive degree.
Degree additivity in $F_1=h(F_1/h)$ then gives
$\deg_w h(w,1-w)=\deg h>0$, contradicting $\Res_w(f_1,f_2)\ne0$.

\begin{proof}[Proof of Proposition~\ref{prop:height-one-exhaustion}]
\noindent\textbf{Case 1.} $t=q$ or $t=-1$.

Here $p_1=x+y$, so Theorems~\ref{t:3.1} and~\ref{t:4.1} give the
two kernels in \eqref{eq:intro-fiber-list} with $\beta=-B$
and $C_5(B)\ne0$.

\smallskip
\noindent\textbf{Case 2.} $(t+1)(q-t)\ne0$.

Put $a=1-qt^2$ and $b=(t+1)(q-t)$. By
Proposition~\ref{boundaries:first}, $a\ne0$ and
$\bar\alpha=\overline{[xy]T_1}=b/a\ne0$.
Comparing $xy$ coefficients in \eqref{eq:boundary-kernel} gives
$[u]g=(D+1)A$. After cancelling $1-t$ before restriction,
\eqref{app:eq-fourth-target} gives
$(1-q^2t^3)\bar Q=(q-1)(t+1)(1+qt^2)\bar\alpha$.
Substituting these identities and $D=(1+B)/(1-B)$ in
\eqref{boundaries:first-complete-normal} and \eqref{boundaries:N4-raw} gives
\begin{equation}\label{e:7.4}
\begin{aligned}
 aA(A+B+1)&=-b(B^2-B+1)\ne0,\\
 (q^2t^3-1)(B+1)(A+B+1)&=(q-1)(t+1)(qt^2+1)(B^2+1).
\end{aligned}
\end{equation}
Here $(1-B)^2(B^2-B+1)(B^2+1)=C_4(B)\ne0$.
If $q^2t^3=1$, the second equation forces $qt^2=-1$, hence
$t=(qt^2)^2/(q^2t^3)=1$ and $q=-1$, contrary to \eqref{eq:generic-hypotheses}.
Put
\[
 X=\frac{(B+1)^2}{B^2+1},\qquad
 \tau=\frac{(q-1)(t+1)(qt^2+1)}{q^2t^3-1}.
\]
The second equation of \eqref{e:7.4} gives $A(B+1)/(B^2+1)=\tau-X$.
Multiplying the first by $(B+1)^2/(B^2+1)^2$ therefore gives
\[
 \tau(\tau-X)
 =\frac{(B+1)^2A(A+B+1)}{(B^2+1)^2}
 =-\frac{bX(3-X)}{2a},
 \qquad 3-X=\frac{2(B^2-B+1)}{B^2+1}.
\]

At $A=0$ and $A=-B-1$ the kernels are $x^2+By^2$ and $(x+y)(x+By)$.
Applying \eqref{e:4.1} with $Y_i=x_i^2$ and $Y_i=x_i$, respectively,
gives $\G_5(K)=C_5(B)\prod_{i<j}(x_i+x_j)=C_5(B)s_{\delta_5}$
in both cases. Thus every lower Schur coefficient of $\G_5(K)$ is
divisible by $A(A+B+1)$ in $\QQ[A,B]$. By \eqref{e:7.4} this
product specializes to $-b(B^2-B+1)/a$, and $B^2-B+1$ also
divides $C_5(B)$. After cancelling $B^2-B+1$, the rank-five residuals in
\eqref{eq:curve-schur-residual} indexed by $(3,3,2,1,1)$
and $(3,2,2,2,1)$ give the cubics in $X$ of the
\hyperref[app:code-quadratic]{quadratic check}. On $(t-1)(qt^3-1)\ne0$,
eliminating $X$ between each cubic and $2a\tau(\tau-X)+bX(3-X)=0$
gives $\bar Y_0=\bar Y_1=0$, contrary to \eqref{lem:curve-resultant} since
\begin{equation}\label{app:eq-quadratic-resultant}
 (\deg Y_0,\deg Y_1)=(\deg_w\rho Y_0,\deg_w\rho Y_1)=(36,37),
 \qquad\gcd(\rho Y_0,\rho Y_1)=1.
\end{equation}

At $t=1$, $\tau=2$, $b=-2a$, and the quadratic gives $(X-1)(X-4)=0$.
At $X=4$ the first Schur residual divided by
$(q-1)(B-1)^2(B^2-B+1)(B^2+1)^3$ equals $-9(q^3-1)\ne0$.
Thus $X=1$, and $A(B+1)/(B^2+1)=\tau-X$ gives
\begin{equation}\label{app:eq-quadratic-unit}
 X=1\quad\Longrightarrow\quad B=0,\quad A=1,\quad K=x(x-y).
\end{equation}
At $qt^3=1$, $\tau=(t+1)^2/t\ne0$ and $b=-a\tau(\tau-2)$.
The quadratic now gives
\begin{equation}\label{app:eq-quadratic-wheel}
 \begin{aligned}
 0&=(X-2)((\tau-2)X-\tau),\qquad
 2-X=\frac{(B-1)^2}{B^2+1}\ne0,\\
 X&=\frac{\tau}{\tau-2}=\frac{(t+1)^2}{t^2+1}
 \quad\Longrightarrow\quad (B-t)(Bt-1)=0.
 \end{aligned}
\end{equation}
In either case $\tau=(B+1)^2/B$ and $B+1\ne0$, so
\[
 A=\frac{B^2+1}{B+1}(\tau-X)
   =\frac{(B+1)(B^2-B+1)}{B}=B^2+B^{-1},
 \qquad K=(x-B^{-1}y)(x-B^2y).\qedhere
\]
\end{proof}

\begin{proof}[Proof of Proposition~\ref{prop:curves-m-ge-three}]
\smallskip
\noindent\textbf{Case 1.} $\bar\alpha\ne0$, $\bar W=0$.

Put $r=m-1$, $p=\bar p_r$ and $T=tq^r$.
Proposition~\ref{boundaries:first} gives regularity of $p_r$ and
$t\notin\{q,1\}$. Since $\bar p_m=(x+y)p$, the rank-two eigenvalue
equations for $p$ and $(x+y)p$, with $M=M_1^{(2)}(q,t)$, give $(q-1)(tx-y)p(qx,y)
 =M((x+y)p)-(x+qy)Mp=(q-1)(Tx-y)p(x,y)$.

Thus $a(z)=\frac{tz-1}{z-1}\frac{p(qz,1)}{p(z,1)}
=\frac{Tz-1}{z-1}$. As in
\eqref{eq:a-linear-coefficient}--\eqref{eq:p-q-shift}, comparison of
$[z]a=1-T$ with the one-row coefficient gives $(q^r-1)(1-t^2q^{r-1})=0$,
and the unique monic solution of the resulting $q$-shift is
$p(x,y)=\prod_{h=0}^{r-1}(x-tq^hy)$.
As $q^r\ne1$ and $1=p(0,1)=(-t)^rq^{\binom r2}$, we have $C=\Disc_r$.

Put $t'=q/t$ and $J=x^2-r_1xy/(D+1)+dy^2$.
By \eqref{eq:boundary-kernel}, $K=pJ$ because $\bar p_m=(x+y)p$.
The symmetric factor $\prod_{i<j}p(x_i,x_j)=D_{r,N}$ pulls out of
the alternant. By \eqref{e:3.9}, the shifted
polynomials are regular and
\[
 \G_N(J)=\frac{\G_N(K)}{D_{r,N}}
 =C_N(d)P_{\delta_N}(X;q,t')\qquad(2\le N\le5).
\]
Now $t'\ne q$ and $(t')^2=q^m\ne1$. Proposition~\ref{prop:height-one-exhaustion}
applied on the image of $C$ under $(q,t)\mapsto(q,q/t)$ therefore gives
$q(t')^3=1$, whence $q^{3m+2}=q^2(t')^6=1$, a contradiction.

\smallskip
\noindent\textbf{Case 2.} $\bar\alpha\ne0$, $\bar W\ne0$.

By Proposition~\ref{boundaries:first} and \eqref{eq:curve-obstruction},
$(q-t)(t-1)(q-Zt^2)\ne0$ on $C$ and $\overline{\mathcal F}=0$.
For $m=2$, put $h=(t-q)/(qt-1)$, $A=[x^2y]K_{\rm raw}-h$ and
$L=D^2+3\ne0$. Since $K_{\rm raw}=(D+1)K$, homogeneity and
\eqref{eq:curve-schur-residual} give
\begin{equation}\label{app:eq-cubic-residual}
 \overline{\mathcal F}=0,\qquad
 [s_{(5,3,3,1)}]\bigl(M_1^{(4)}-E_{2\delta_4}^{(4)}\bigr)
 \G_4(K_{\rm raw})=0 .
\end{equation}
As $h=[xy]\bar p_2-1$, \eqref{eq:raw-normalization} and
\eqref{boundaries:normal-raw} give $A=hD-r_1$.
Thus $b=A-(h+2)D=-(r_1+2D)$ satisfies
$b^2+2Db+\bar\alpha L=0$ by \eqref{boundaries:first-complete-normal}.
After division by $-8(q-1)$, the remainder of the Schur coefficient
in \eqref{app:eq-cubic-residual} modulo this monic quadratic in $A$
is $L\ell(AD,D^2,1)$, where $\ell$ is the linear form in the
\hyperref[app:code-cubic]{cubic check}. Its denominators divide
$(qt-1)^3(q^3t^2-1)$, a unit by \eqref{boundaries:first-parameter-units}.
Consequently $\bar\ell(AD,D^2,1)=0$, and \eqref{app:eq-fourth-scalar}
gives
\[
 \overline{\ell\bigl(3V(U+(h+2)V),3V^2,U-V^2\bigr)}
 =\frac{3\bar U}{L}\bar\ell(AD,D^2,1)=0.
\]
This and $\overline{\mathcal F}=0$ give $\bar H_0=\overline{\mathcal N}=0$
by the cleared identities in the cubic check, whose left-hand prefactors
are units since $q(q+1)(q-t)(t-1)(qt^2-1)\ne0$.
This contradicts \eqref{lem:curve-resultant}, since
\begin{equation}\label{app:eq-cubic-resultant}
 (\deg_w\rho H_0,\deg_w\rho\mathcal N)
 =(\deg H_0,\deg\mathcal N)=(17,32),
 \qquad \gcd(\rho H_0,\rho\mathcal N)=1 .
\end{equation}

For $m\ge3$, define
\begin{equation}\label{e:C.4}
 B(q,t,Z)=(t-q^2)(t-q^3)(qt-1)(q^2t-1)(Zt^2-q^2)(Zt^2-q^3).
\end{equation}
Treat $q,t,Z$ as independent. By \eqref{app:eq-odd-third-row}
and \eqref{boundaries:a-j}, the numerator of
$-E\alpha^2\theta\eta(Z/q^2)$ in \eqref{uniform:third-product}
is, up to a nonzero scalar, $q^5Z^5(Z-q)(Z-q^2)(Z-1)^2(q-t)^3(t-1)^3(q-Zt^2)^2 B(q,t,Z)$. Let $H$ be the monic numerator of $\mathcal F$ in the same variables.
The denominator of $\mathcal F$ remains nonzero in $\QQ(q,t)$ after $Z=q^m$.
Clearing both denominators before restricting to $C$ gives
$\overline{B(q,t,q^m)}=\overline{H(q,t,q^m)}=0$,
since all factors preceding $B$ are units. If $q$ were constant on $C$,
$B(q,t,q^m)=0$ would also force $t$ constant. Hence the resultant
$\Res_t(B,H)|_{Z=q^m}$ vanishes identically in $q$ by the
B\'ezout identity. At $q=2$ the $t$-degrees are preserved
(\hyperref[app:code-height]{height calculation}), so
$R(2^m)=0$ for $R(Z)=\Res_t(B(2,t,Z),H(2,t,Z))$.

Writing $\operatorname{pp}_Z$ for the primitive part in $\ZZ[Z]$,
the same calculation gives
\begin{equation}\label{app:eq-F-nonzero}
\begin{aligned}
 R(16)&\ne0,\qquad
 \operatorname{pp}_Z\!\left(Z^{-40}R(64Z)\right)\equiv1\pmod2,\\
 \gcd_{\QQ(q)[t]}\bigl(B(q,t,q^m),H(q,t,q^m)\bigr)
 &=\begin{cases}(t-1)(t-q^{-1}),&m=3,\\ t-q^{-2},&m=5.\end{cases}
\end{aligned}
\end{equation}
Since the primitive part is odd at $Z=2^{m-6}$ for $m\ge6$,
the first line excludes $m=4$ and all $m\ge6$. For $m=3,5$ the gcd then
forces $(t-1)(q-Zt^2)=0$ on $C$, contrary to $\bar\alpha\ne0$.

\smallskip
\noindent\textbf{Case 3.} $\bar\alpha=0$.

By \eqref{boundaries:alpha} and \eqref{boundaries:first-parameter-units},
$(q-t)(t-1)(1-q^{m-1}t^2)=0$ on $C$. It remains to exclude
$m=2s+1$, $t=q^{-s}$, $s\ge1$. Put $n=s+1$ and
$\nu=\operatorname{ord}_{t=q^{-s}}$. Since $(t;q)_k$ has a simple
zero precisely when $k>s$, \eqref{boundaries:alpha} and \eqref{eq:row-prelim} give
$\nu(\alpha)=1$ and, for $0\le j\le 2s$,  $\nu\bigl(\alpha[x^{2s-j}y^j]p_{2s}\bigr)
 =1+\mathbf1_{j>s}+\mathbf1_{j<s}-1=\mathbf1_{j\ne s}$.

Thus \eqref{boundaries:B1} gives
\[
 \bar T_1=\overline{\alpha xy\,p_{2s}}=\gamma(xy)^n,\qquad
 \bar R_1=\frac{\gamma u^n}{\bar p_m(u,1)},\qquad \gamma\ne0 .
\]
Thus $r_1\ne0$ by \eqref{boundaries:first-complete-normal}. The factor
$E$ in \eqref{app:eq-odd-third-row} is a unit on $C$. The only possible
vanishing factors occur for $s=1,2$, when
$q^{s+1}-Zt=q^{s+1}(1-q^st)$ cancels the numerator factor $q^st-1$
before restriction. All remaining factors are units since $q$ has infinite order.

Write $[f,g,h]_I$ for the coefficient minor with rows $I=(1,n,n+1)$.
Since $\bar p_m(0,1)=1$, the leading terms of
$\bar f_0,\bar f_1,\bar f_2$ are $u,\gamma u^n,\gamma u^{n+1}$.
By \eqref{eq:third-row-projection} and column linearity in
\eqref{boundaries:third-row}, we obtain the contradiction $0=\overline{[f_0,f_1,R_3]_I}
  =\bar E\,\overline{[f_0,f_1,f_2]_I}
  =\bar E\gamma^2\ne0.\qedhere$
\end{proof}

\section{Exact verification}\label{app:exact-verification}
Run \texttt{python3 verify.py} with Python 3.10 or later and SymPy~1.14.
For a symmetric polynomial $H$ in $N$ variables, the scripts extract
Schur coefficients by $[s_\nu]H=[X^{\nu+\delta_N}](\Delta_N H)$.
The accompanying \texttt{verification-notes.pdf} gives the details
of the five calculations in the order below.

\begin{itemize}
\item\phantomsection\label{app:code-diagonal}
\texttt{check\_boundary\_rows.py} computes the three Pieri coefficients
$0,\alpha(\theta-1),\theta H$ of $p_mR_2$, giving
\eqref{app:eq-second-target}. For the third row, the Pieri
recurrence gives $p_mR_3=au(1+u)p_m+\alpha(b(1+u+u^2)+Eu)u p_{m-1}$,
with $E$ as in \eqref{app:eq-odd-third-row}.
The script checks the coefficient minor that gives \eqref{uniform:third-product}
and the six factors of $B(q,t,Z)$ in \eqref{e:C.4}.

\item\phantomsection\label{app:code-rankfour}
\texttt{check\_rankfour.py} extracts $[s_{(2m,m,1)}][z^{3m-1}]$
on the target and kernel sides of
\eqref{app:eq-fourth-target}--\eqref{app:eq-fourth-residual}.
It reduces the residual modulo the rank-three relation and checks
the scalar obstruction \eqref{eq:curve-obstruction} obtained by
the normalization in \eqref{app:eq-fourth-scalar}.

\item\phantomsection\label{app:code-quadratic}
\texttt{check\_quadratic.py} extracts the rank-five Schur residuals
indexed by $(3,3,2,1,1)$ and $(3,2,2,2,1)$. Put
$X=(B+1)^2/(B^2+1)$ and let $\mathscr E$ be the cleared quadratic from
\eqref{e:7.4}. For the two normalized Schur cubics $G_i$, the script
takes the primitive parts $Y_i$ of $\Res_X(\mathscr E,G_i)/J$, where
$J=q^2(q-t)(t-1)(qt^2-1)(qt^3-1)^2(q^2t^3-1)^2$.
This divisor is a unit on the branch in \eqref{app:eq-quadratic-resultant}.
Under the reduction $\rho$ in \eqref{lem:curve-resultant}, the total
degrees $(36,37)$ are
preserved and $\gcd(\rho Y_0,\rho Y_1)=1$ as in
\eqref{app:eq-quadratic-resultant}. The script also checks the
normalized residual $-9(q^3-1)$ at $t=1$, $X=4$ and the endpoint
factorization on $qt^3=1$ used in
\eqref{app:eq-quadratic-unit}--\eqref{app:eq-quadratic-wheel}.

\item\phantomsection\label{app:code-cubic}
\texttt{check\_cubic.py} uses
$K_{\rm raw}=(D+1)x^3+(A+h)x^2y+(A-h)xy^2+(D-1)y^3$.
It divides the $(5,3,3,1)$ Schur residual in
\eqref{app:eq-cubic-residual} by $-8(q-1)$ and reduces it modulo
the first boundary equation, giving $(D^2+3)\ell(AD,D^2,1)$.
The cleared identities in the notes give $H_0$ and $\mathcal N$.
The same reduction $\rho$ preserves their total degrees $(17,32)$
and gives $\gcd(\rho H_0,\rho\mathcal N)=1$, as in
\eqref{app:eq-cubic-resultant}.

\item\phantomsection\label{app:code-height}
\texttt{check\_height.py} forms
$R(Z)=\Res_t(B(2,t,Z),H(2,t,Z))$, where $H$ is the monic numerator
of $\mathcal F$ and $B$ is given by \eqref{e:C.4}.
It checks preservation of the $t$-degrees $(8,16)$ at $q=2$,
$\deg_Z R=120$, and $\operatorname{ord}_{Z=0}R=40$.
It then verifies $R(16)\ne0$,
$\operatorname{pp}_Z(Z^{-40}R(64Z))\equiv1\pmod2$, and the two
monic gcds in $\QQ(q)[t]$ at $m=3,5$, as in
\eqref{app:eq-F-nonzero}.
\end{itemize}

\section*{Acknowledgments}
The research is partially supported by Simons Foundation (No.~\mbox{MP-TSM-00002518}).
\section*{Generative AI Disclosure}
ChatGPT was used to assist with manuscript editing,
the proofs of Propositions~\ref{prop:height-one-exhaustion}
and~\ref{prop:curves-m-ge-three} in Appendix~\ref{app:proofs},
and the development of the verification scripts described in
Appendix~\ref{app:exact-verification}.
The authors have reviewed and verified all AI-assisted content
and take full responsibility for this paper.
\section*{Data Availability Statement}
The Python scripts and accompanying verification notes for the exact
computations in Appendix~\ref{app:exact-verification} are available
in the following GitHub repository.
\par\noindent
\url{https://github.com/ziyang0417/macdonald-staircase-verification}.

\end{document}